\documentclass[11pt]{article}%
\usepackage{amssymb}
\usepackage{amsfonts}
\usepackage{amsmath}
\usepackage{graphicx}%
\providecommand{\U}[1]{\protect\rule{.1in}{.1in}}
\begin{document}

\title{Asymptotic behavior of the Eta-function}
\author{P. Van Mieghem\thanks{dr. W. van der Horstlaan 30, 2641 RV Pijnacker,
Netherlands; \emph{email}: Piet@VanMieghem.org}}
\date{for my son Nathan (5 December 1994 - 12 February 2012)\\
v1.: 5 December 2026\\
v2.: 24 December 2026\\
v3.: 30 December 2026}
\maketitle

\begin{abstract}
We consider the Eta-function $\eta\left(  s\right)  =\left(  1-2^{1-s}\right)
\zeta\left(  s\right)  $, where $\zeta\left(  s\right)  $ is the Riemann
Zeta-function. The Eta-function is an entire function in complex $s=\sigma
+iT$-plane. We compute the order of the Eta-function $\eta\left(
\sigma+iT\right)  $ for large $T>0$ in the critical strip $0<\sigma<1$ and
verify the Lindel\"{o}f hypothesis only with classical complex function theory.

\vspace{0.5cm} \emph{Mathematics Subject Classification 11M06
\textperiodcentered\ 11C20}

\textsf{AI software has not been used in the computations.}

\end{abstract}

\section{Introduction}

Riemann's 1859 epoch-making paper \emph{Ueber die Anzahl der Primzahlen unter
einer gegebenen Gr\"{o}sse} \cite{Riemann} started the theory of the Riemann
Zeta-function $\zeta(s)$ as a complex function of $s=\sigma+iT$. The
importance of $\zeta\left(  s\right)  $ for number theory has attracted a
considerable amount of attention \cite{Titchmarshzeta,Edwards,Ivic,Voronin}.
Even today, 167 years\footnote{The integer 167 is the 39-th prime number.}
later, the Riemann Zeta-function has kept its secrets, especially in the
critical strip $(0<\operatorname{Re}(s)=\sigma<1)$. Neither the precise
location of the non-trivial zeros nor the asymptotic behavior in the critical
strip has been unraveled\footnote{The Riemann hypothesis was announced as
proved on 20 November 2026, by Levent Alp\"{o}ge, a mathematician at the
company Anthropic, working in collaboration with the AI model Claude.}.
However, Riemann himself \cite{Riemann} considered it very likely that all
non-trivial zeros have real part $\frac{1}{2}$. This is the famous Riemann
hypothesis (RH). The second hypothesis about the asymptotic behavior
conjectured by Lindel\"{o}f \cite{Lindelof} in 1908 states that the
order\footnote{The order $\mu(\sigma)$ of a function $f(s)$ is defined, for
each $\sigma$, as the lower bound of real numbers $x$ such that $f(\sigma
+iT)=O(T^{x})$ when $T\rightarrow\infty$. In the theory of Dirichlet series
\cite[p. 299]{Titchmarshfunctions}, the function $\mu(\sigma)$ is shown to be
a positive, decreasing convex and continuous function of $\sigma.$}
$\mu\left(  \sigma\right)  $ of $\zeta(\sigma+iT)$ in the critical strip
equals $\mu(\sigma)=\frac{1}{2}-\sigma$ for $\sigma\leq\frac{1}{2}$ and
$\mu(\sigma)=0$ for $\sigma>\frac{1}{2}$. The consequences of the truth of
both hypotheses are discussed in Chapter 13 and 14 in the great book of
Titchmarsh and Heath-Brown \cite{Titchmarshzeta}.

Here, we investigate the Eta-function, $\eta(s)=(1-2^{1-s})\zeta(s)$ which is
closely related to the Riemann Zeta-function $\zeta(s)$, is of the same order
and has the same zeros, except for the \textquotedblleft
trivial\textquotedblright\ zeros of $\eta(s)$ at $s=1+\frac{2k\pi i}{\log(2)}$
(where $k\in\mathbb{Z}_{0}$). Moreover, the Eta-function is an entire function
and has a Dirichlet series,%
\begin{equation}
\eta(s)=\sum_{k=1}^{\infty}\frac{(-1)^{k-1}}{k^{s}}
\label{Dirichlet_series_Eta_function}%
\end{equation}
convergent for $\sigma>0$. These two properties are an advantage over the
Riemann Zeta-function $\zeta(s)$. The classical integral of the Eta-function%
\begin{equation}
\eta\left(  s\right)  =\frac{1}{\Gamma\left(  s\right)  }\int_{0}^{\infty
}\frac{x^{s-1}}{1+e^{x}}dx \label{eta_classical_integral}%
\end{equation}
converges for $\operatorname{Re}\left(  s\right)  >0$.

\subsection{Outline}

The difficulty in single integrals for the Eta-function $\eta\left(
\sigma+iT\right)  $, in particular (\ref{eta_classical_integral}), is to
eliminate the exponential factor $e^{-\frac{\pi}{2}T}$ that dominates for
large $T$. Therefore, we start with the double integral
(\ref{abs_eta(s)Gamma(s)}). After Hecke's transformation, we rewrite the
double integral as two nested single integrals in
(\ref{abs_eta(s)Gamma(s)_Mellin_complex}), one only depending on $\sigma$, the
other on $T$, leading to our key function $H_{T}\left(  t\right)  $ which is
expressed in (\ref{I_T(t)_integral_absEtaGamma})%
\[
H_{T}\left(  t\right)  =\int_{0}^{\infty}\frac{\cos\left(  2Tx\right)
}{\left(  1+e^{te^{x}}\right)  \left(  1+e^{te^{-x}}\right)  }dx
\]
as a cosine transform. Our starting integral is $\left\vert \eta\left(
\sigma+iT\right)  \Gamma\left(  \sigma+iT\right)  \right\vert ^{2}=4\int
_{0}^{\infty}t^{2\sigma-1}H_{T}\left(  t\right)  dt$ in
(\ref{abs_eta(s)Gamma(s)_Mellin_I_T(t)_integral}), which we split into two
parts in Section \ref{sec_splitting_integral_2parts}. The deep-tail integral
$\int_{\nu}^{\infty}t^{2\sigma-1}H_{T}\left(  t\right)  dt$ can be
approximated as an order estimate in $\nu$, because $H_{T}\left(  t\right)  $
exponentially decays with rate $2$ for large $t$ (Section
\ref{sec_expon_decay_IT(t)}). Hence, we arrive at%
\[
\left\vert \eta\left(  \sigma+iT\right)  \Gamma\left(  \sigma+iT\right)
\right\vert ^{2}=4\int_{0}^{\nu}t^{2\sigma-1}H_{T}\left(  t\right)
dt+\sqrt{\pi}\left(  1+O\left(  \frac{1}{\nu}\right)  \right)  \nu
^{2\sigma-\frac{3}{2}}e^{-2\nu}%
\]
in (\ref{abs_eta(s)Gamma(s)_order_nu_approximation}), where the integration
range $0\leq t\leq\nu$ is finite and where $\nu$ is a sufficiently large,
tunable real parameter.

We reformulate the cosine transform (\ref{I_T(t)_integral_absEtaGamma})
representation of $H_{T}\left(  t\right)  $ as complex contour integral in
Section \ref{sec_I_T(t)_as_complex_integral}. Appendix
\ref{sec_residues_contour_int_finite_rectangle} computes the contour integral
around a finite rectangle of length $2\xi$ and height $2\pi$ with Cauchy's
residue theory, yielding (\ref{I_T(t)_Finite_Rectangle_contour_residues}).
Section \ref{sec_limit_xi_infty} investigates the limit $\xi\rightarrow\infty$
and establishes relation
(\ref{I_T(t)_integral_absEtaGamma_residue_sums_Zeta(1-2iT)}),
\[
H_{T}\left(  t\right)  =-\frac{\operatorname{Re}\left[  \left(  \frac{\pi}%
{t}\right)  ^{2iT}\Lambda_{1}\left(  T\right)  \right]  }{2\cosh\left(
T\pi\right)  }+\frac{\sum_{k=0}^{\infty}\frac{\sin\left(  2T\log\left(
\frac{\pi}{t}\left\vert 2k+1\right\vert \right)  \right)  \tan\left(
\frac{t^{2}}{2\pi\left\vert 2k+1\right\vert }\right)  }{2k+1}}{2\sinh\left(
T\pi\right)  }%
\]
valid for $T>0$ and $t>0$, avoiding the poles of $\tan\left(  \frac{t^{2}%
}{2\pi\left\vert 2k+1\right\vert }\right)  $. The $k$-series in
(\ref{I_T(t)_integral_absEtaGamma_residue_sums_Zeta(1-2iT)}) is absolutely
convergent (Appendix \ref{sec_sin_tan_k_series_HT(t)}) and can be term-wise
integration. Thus, (\ref{abs_eta(s)Gamma(s)_order_nu_approximation}) becomes
the nice (\ref{abs_eta(s)Gamma(s)_asymptotic_parameter_nu_Lambda}),%
\begin{align*}
\left\vert \eta\left(  \sigma+iT\right)  \Gamma\left(  \sigma+iT\right)
\right\vert ^{2}  &  =-\frac{\nu^{2\sigma}\operatorname{Re}\left[
\frac{\left(  \frac{\pi}{\nu}\right)  ^{2iT}\Lambda_{1}\left(  T\right)
}{\sigma-iT}\right]  }{\cosh\left(  \pi T\right)  }+\frac{\operatorname{Im}%
\left(  2^{\sigma-iT}\pi^{\sigma+iT}\sum_{k=0}^{\infty}\frac{\int_{0}%
^{\frac{\nu^{2}}{2\pi\left\vert 2k+1\right\vert }}x^{\sigma-iT-1}\tan\left(
x\right)  dx}{\left(  2k+1\right)  ^{1-\sigma-iT}}\right)  }{\sinh\left(
T\pi\right)  }\\
&  \hspace{0.5cm}+\sqrt{\pi}\left(  1+O\left(  \frac{1}{\nu}\right)  \right)
\nu^{2\sigma-\frac{3}{2}}e^{-2\nu}%
\end{align*}
If we choose in (\ref{abs_eta(s)Gamma(s)_asymptotic_parameter_nu_Lambda}) the
real, tunable parameter $\nu=\frac{\pi}{2}T$, the large order approximation of
$\left\vert \Gamma\left(  \sigma+iT\right)  \right\vert ^{2}$ precisely
cancels the exponential factor $e^{-\pi T}$, leading to
(\ref{abs_eta(s+iT)^2_asymptotic_T_Lambda}) and our order estimate in
(\ref{abs_eta(s+iT)^2_rough_order_estimate}), in which only the large $T$
asymptotic of $\Phi_{\sigma}\left(  T;\xi\right)  $ in (\ref{def_PHI_series})
needs to be estimated. The functional equation (Section
\ref{sec_func_eq_square_eta}) and Appendix \ref{sec_computation_order_PHI}
show that the highest possible best\footnote{As in footnote 3} order of
$T^{1-2\sigma}\Phi_{\sigma}\left(  T;\xi\right)  $ does not exceed $O\left(
T^{\varepsilon}\right)  $, so that our order estimate
(\ref{abs_eta(s+iT)^2_rough_order_estimate}) indicates that $\left\vert
\eta\left(  \frac{1}{2}+iT\right)  \right\vert ^{2}=O\left(  T^{\varepsilon
}\right)  $. Our result agrees with Lindel\"{o}f's conjecture, known as the
Lindel\"{o}f hypothesis (LH).

\subsection{Personal contemplation}

The remainder only uses function theory known in the days of Gauss, Cauchy and
Riemann. The paper is written in their style, though with many intermediate
steps and footnotes to ease the reading. Formalization in a \textquotedblleft
theorem-proof\textquotedblright\ style\ is postponed (and left, perhaps, to
AI?), because I believe that the idea should prevail, rather than the
technicalities. Since the Riemann hypothesis has been proved recently by an AI
machine, my result here\footnote{My mathematical investigations started in the
beginning of 1993 at MIT, where I discovered Titchmarsh and Heath-Brown's book
\cite{Titchmarshzeta}\ on the Riemann Zeta-function. At that time, still young
and unexperienced, I could hardly believe that the main driver, the
verification of the famous RH, was really so hard. I embarked on the problem
by concentrating on LH. My sparring partner was Professor Heath-Brown, who
masterly pointed after every new attempt to an error, mostly of a subtle
nature. Gradually, I entered the field of frustration and learned that LH --
certainly RH -- was, indeed, of a magnificant difficulty, and, therefore, so
immensively attractive to spend (or, should I say, \textquotedblleft
lose\textquotedblright) time on. It is difficult to estimate how much time
over 33 years that I have spent in the \textquotedblleft complex
plane\textquotedblright, wandering around in vain, but sometimes finding a
nice, minor result. Finally, though abruptly, AI machines have ended my
journey.} is superfluous, because RH implies LH. The proof of RH by a machine,
that outperforms any human, marks the end of the \emph{romantic period of
mathematics}. Nevertheless, I have decided to publish, because the method is
relatively short and understandable to all who know Cauchy's mighty integral theorem.

\section{The absolute value $\left\vert \eta\left(  \sigma+iT\right)
\Gamma\left(  \sigma+iT\right)  \right\vert ^{2}$}

For $s=\sigma+iT$, the reflection principle \cite[Sec. 4.5 on p.
155]{Titchmarshfunctions} and the classical integral
(\ref{eta_classical_integral}) allows us to compute%
\begin{align*}
\left\vert \eta\left(  s\right)  \Gamma\left(  s\right)  \right\vert ^{2}  &
=\eta\left(  s\right)  \Gamma\left(  s\right)  \left(  \eta\left(  s\right)
\Gamma\left(  s\right)  \right)  ^{\ast}=\eta\left(  s\right)  \Gamma\left(
s\right)  \eta\left(  s^{\ast}\right)  \Gamma\left(  s^{\ast}\right) \\
&  =\eta\left(  \sigma+iT\right)  \Gamma\left(  \sigma+iT\right)  \eta\left(
\sigma-iT\right)  \Gamma\left(  \sigma-iT\right) \\
&  =\int_{0}^{\infty}\frac{x^{\sigma+iT-1}}{1+e^{x}}dx\int_{0}^{\infty}%
\frac{y^{\sigma-iT-1}}{1+e^{y}}dy
\end{align*}
which results in the double integral%
\[
\left\vert \eta\left(  s\right)  \Gamma\left(  s\right)  \right\vert ^{2}%
=\int_{0}^{\infty}\int_{0}^{\infty}\frac{\left(  xy\right)  ^{\sigma-1}\left(
\frac{x}{y}\right)  ^{iT}}{\left(  1+e^{x}\right)  \left(  1+e^{y}\right)
}dxdy
\]
Separating real and imaginary part leads to%
\begin{align}
\left\vert \eta\left(  \sigma+iT\right)  \Gamma\left(  \sigma+iT\right)
\right\vert ^{2}  &  =\int_{0}^{\infty}\int_{0}^{\infty}\frac{\left(
xy\right)  ^{\sigma-1}\cos\left(  T\log\left(  \frac{x}{y}\right)  \right)
}{\left(  1+e^{x}\right)  \left(  1+e^{y}\right)  }%
dxdy\label{abs_eta(s)Gamma(s)}\\
0  &  =\int_{0}^{\infty}\int_{0}^{\infty}\frac{\left(  xy\right)  ^{\sigma
-1}\sin\left(  T\log\left(  \frac{x}{y}\right)  \right)  }{\left(
1+e^{x}\right)  \left(  1+e^{y}\right)  }dxdy
\label{abs_eta(s)Gamma(s)_sin_zero}%
\end{align}

\subsection{Hecke's transformation}

We invoke Hecke's transformation \cite[p. 56]{Rademacher}%

\[
u=xy\text{ and }v=\sqrt{\frac{y}{x}}%
\]
or%
\[
x=\sqrt{u}v^{-1}\text{ and }y=\sqrt{u}v
\]
The corresponding Jacobian $dxdy=\left\vert
\begin{array}
[c]{cc}%
\frac{\partial x}{\partial u} & \frac{\partial x}{\partial v}\\
\frac{\partial y}{\partial u} & \frac{\partial y}{\partial v}%
\end{array}
\right\vert dudv=\left\vert
\begin{array}
[c]{cc}%
\frac{1}{2v\sqrt{u}} & -\frac{\sqrt{u}}{v^{2}}\\
\frac{v}{2\sqrt{u}} & \sqrt{u}%
\end{array}
\right\vert dudv=\frac{1}{v}dudv$ transforms the integrals
(\ref{abs_eta(s)Gamma(s)}) and (\ref{abs_eta(s)Gamma(s)_sin_zero}) to%
\[
\left\vert \eta\left(  \sigma+iT\right)  \Gamma\left(  \sigma+iT\right)
\right\vert ^{2}=\int_{0}^{\infty}\int_{0}^{\infty}\frac{u^{\sigma-1}%
\cos\left(  2T\log v\right)  }{\left(  1+e^{\sqrt{u}v^{-1}}\right)  \left(
1+e^{\sqrt{u}v}\right)  }\frac{1}{v}dudv
\]
and%
\[
0=\int_{0}^{\infty}\int_{0}^{\infty}\frac{u^{\sigma-1}\sin\left(  2T\log
v\right)  }{\left(  1+e^{\sqrt{u}v^{-1}}\right)  \left(  1+e^{\sqrt{u}%
v}\right)  }\frac{1}{v}dudv
\]
Let $t=\sqrt{u}$, then%
\[
\left\vert \eta\left(  \sigma+iT\right)  \Gamma\left(  \sigma+iT\right)
\right\vert ^{2}=2\int_{0}^{\infty}\int_{0}^{\infty}\frac{t^{2\sigma-1}%
\cos\left(  2T\log v\right)  }{\left(  1+e^{tv^{-1}}\right)  \left(
1+e^{tv}\right)  }\frac{1}{v}dvdt
\]
which we write as a Mellin transform (for real $\sigma$),%
\begin{equation}
\left\vert \eta\left(  \sigma+iT\right)  \Gamma\left(  \sigma+iT\right)
\right\vert ^{2}=2\int_{0}^{\infty}t^{2\sigma-1}\left(  \int_{0}^{\infty}%
\frac{\cos\left(  2T\log v\right)  }{\left(  1+e^{tv^{-1}}\right)  \left(
1+e^{tv}\right)  }\frac{dv}{v}\right)  dt \label{abs_eta(s)Gamma(s)_Mellin}%
\end{equation}
while%
\begin{equation}
0=\int_{0}^{\infty}t^{2\sigma-1}\left(  \int_{0}^{\infty}\frac{\sin\left(
2T\log v\right)  }{\left(  1+e^{tv^{-1}}\right)  \left(  1+e^{tv}\right)
}\frac{1}{v}dv\right)  dt \label{nul_Mellin}%
\end{equation}
Combining (\ref{abs_eta(s)Gamma(s)_Mellin}) and (\ref{nul_Mellin}) leads, for
real $\sigma>0$ and all real $T$, to%
\begin{equation}
\left\vert \eta\left(  \sigma+iT\right)  \Gamma\left(  \sigma+iT\right)
\right\vert ^{2}=2\int_{0}^{\infty}t^{2\sigma-1}\left(  \int_{0}^{\infty}%
\frac{v^{2Ti}}{\left(  1+e^{tv^{-1}}\right)  \left(  1+e^{tv}\right)  }%
\frac{dv}{v}\right)  dt \label{abs_eta(s)Gamma(s)_Mellin_complex}%
\end{equation}

\subsection{Verification of (\ref{abs_eta(s)Gamma(s)_Mellin_complex})}

Substituting in (\ref{abs_eta(s)Gamma(s)_Mellin_complex}) the geometric series%
\[
\left\{
\begin{array}
[c]{l}%
\frac{1}{1+e^{tv^{-1}}}=\frac{e^{-tv^{-1}}}{1+e^{-tv^{-1}}}=e^{-tv^{-1}}%
\sum_{k=0}^{\infty}\left(  -e^{-tv^{-1}}\right)  ^{k}=\sum_{k=0}^{\infty
}\left(  -1\right)  ^{k}e^{-\left(  k+1\right)  tv^{-1}}\\
\frac{1}{1+e^{tv}}=\sum_{n=0}^{\infty}\left(  -1\right)  ^{n}e^{-\left(
n+1\right)  tv}%
\end{array}
\right.
\]
and reversing the sums and integral, which is allowed by absolute convergence,
yields%
\[
2H_{T}\left(  t\right)  =\int_{0}^{\infty}\frac{v^{2iT-1}}{\left(
1+e^{tv^{-1}}\right)  \left(  1+e^{tv}\right)  }dv=\sum_{k=0}^{\infty}\left(
-1\right)  ^{k}\sum_{n=0}^{\infty}\left(  -1\right)  ^{n}\int_{0}^{\infty
}e^{-\left(  k+1\right)  \frac{t}{v}}e^{-\left(  n+1\right)  tv}v^{iT-1}dv
\]
Invoking Schl\"{a}fli's integral \cite[p. 181]{Watson}, for $\operatorname{Re}%
\left(  a\right)  >0$, $\operatorname{Re}\left(  b\right)  >0$ and any $s$,
for the modified Bessel function
\[
\int_{0}^{\infty}x^{s-1}e^{-ax-b/x}dx=2\left(  \frac{b}{a}\right)  ^{\frac
{s}{2}}K_{s}\left(  2\sqrt{ab}\right)
\]
results in%
\[
\int_{0}^{\infty}\frac{v^{2iT-1}}{\left(  1+e^{tv^{-1}}\right)  \left(
1+e^{tv}\right)  }dv=2\sum_{k=0}^{\infty}\left(  -1\right)  ^{k}\sum
_{n=0}^{\infty}\left(  -1\right)  ^{n}\left(  \frac{k+1}{n+1}\right)
^{iT}K_{2iT}\left(  2t\sqrt{\left(  n+1\right)  \left(  k+1\right)  }\right)
\]
which is rewritten as%
\begin{equation}
H_{T}\left(  t\right)  =\frac{1}{2}\int_{0}^{\infty}\frac{v^{2Ti-1}}{\left(
1+e^{tv^{-1}}\right)  \left(  1+e^{tv}\right)  }dv=\sum_{k=1}^{\infty}\left(
-1\right)  ^{k}\sum_{n=1}^{\infty}\left(  -1\right)  ^{n}\left(  \frac{k}%
{n}\right)  ^{iT}K_{2iT}\left(  2t\sqrt{nk}\right)  \label{def_H_T(t)}%
\end{equation}
As shown in the sequel, $H_{T}\left(  t\right)  $ is our key function.

Substitution of (\ref{def_H_T(t)}) into
(\ref{abs_eta(s)Gamma(s)_Mellin_complex}) gives%
\begin{align*}
\left\vert \eta\left(  \sigma+iT\right)  \Gamma\left(  \sigma+iT\right)
\right\vert ^{2}  &  =2\int_{0}^{\infty}t^{2\sigma-1}\left(  \int_{0}^{\infty
}\frac{v^{2iT-1}}{\left(  1+e^{tv^{-1}}\right)  \left(  1+e^{tv}\right)
}dv\right)  dt\\
&  =4\sum_{k=1}^{\infty}\left(  -1\right)  ^{k}\sum_{n=1}^{\infty}\left(
-1\right)  ^{n}\left(  \frac{k}{n}\right)  ^{iT}\int_{0}^{\infty}t^{2\sigma
-1}\left(  K_{2iT}\left(  2t\sqrt{nk}\right)  \right)  dt
\end{align*}
Let $u=2t\sqrt{nk}$, then%
\[
\int_{0}^{\infty}t^{2\sigma-1}\left(  K_{2iT}\left(  2t\sqrt{nk}\right)
\right)  dt=\frac{1}{2^{2\sigma}n^{\sigma}k^{\sigma}}\int_{0}^{\infty
}u^{2\sigma-1}K_{2iT}\left(  u\right)  du
\]
Invoking $\int_{0}^{\infty}u^{\sigma-1}K_{\nu}\left(  u\right)  du=2^{\sigma
-2}\Gamma\left(  \frac{\sigma-\nu}{2}\right)  \Gamma\left(  \frac{\sigma+\nu
}{2}\right)  $ in \cite[10.43.19]{Olver}, valid for $\sigma>\operatorname{Re}%
\left(  \nu\right)  $, yields%
\[
\int_{0}^{\infty}t^{2\sigma-1}\left(  K_{2iT}\left(  2t\sqrt{nk}\right)
\right)  dt=\frac{1}{4n^{\sigma}k^{\sigma}}\Gamma\left(  \sigma-iT\right)
\Gamma\left(  \sigma+iT\right)
\]
Finally, we return to the Dirichlet series
(\ref{Dirichlet_series_Eta_function}) representation, convergent for
$\operatorname{Re}\left(  s\right)  >0$,%
\[
\left\vert \eta\left(  \sigma+iT\right)  \Gamma\left(  \sigma+iT\right)
\right\vert ^{2}=\left\vert \Gamma\left(  \sigma+iT\right)  \right\vert
^{2}\sum_{k=1}^{\infty}\frac{\left(  -1\right)  ^{k}}{k^{\sigma-iT}}\sum
_{n=1}^{\infty}\frac{\left(  -1\right)  ^{n}}{n^{\sigma+iT}}%
\]
which demonstrates the correctness of (\ref{abs_eta(s)Gamma(s)_Mellin_complex}).

\section{The function $H_{T}\left(  t\right)  $}

\label{sec_function_HT(t)}This Section \ref{sec_function_HT(t)} presents
properties of the real function $H_{T}\left(  t\right)  $ in the real
parameters $t\geq0$ and $T$. Section \ref{sec_invariance} reformulates
$H_{T}\left(  t\right)  $ as a cosine transform in
(\ref{I_T(t)_integral_absEtaGamma}). Two asymptotic $t-$regimes are
investigates in Section \ref{sec_asymptotic_regimes_HT(t)}: (i) For the large
values of $t$ in Section \ref{sec_expon_decay_IT(t)}, the modified Bessel
expression (\ref{def_H_T(t)}) specifies the exponential decay rate in $t$.
(ii) The small $t$-value regime in Section \ref{sec_small_t_HT(t)} possesses a
nice \textquotedblleft Taylor series-like\textquotedblright\ expansion
(\ref{Taylor_almost_expansion_H_T(t)}), that is deduced from an inverse Mellin
transform in Appendix \ref{sec_inverse_Mellin_transform}.

\subsection{Invariance under substitution $w=\frac{1}{v}$}

\label{sec_invariance}The $v$-integrals in (\ref{abs_eta(s)Gamma(s)_Mellin})
and (\ref{nul_Mellin}) are invariant under substitution $w=\frac{1}{v}$.
Indeed, with (\ref{nul_Mellin}), the integral (\ref{def_H_T(t)}) is split as%
\[
2H_{T}\left(  t\right)  =\int_{0}^{\infty}\frac{\cos\left(  2T\log v\right)
}{\left(  1+e^{tv^{-1}}\right)  \left(  1+e^{tv}\right)  }\frac{1}{v}%
dv=\int_{0}^{1}\frac{\cos\left(  2T\log w\right)  }{\left(  1+e^{tw^{-1}%
}\right)  \left(  1+e^{tw}\right)  }\frac{dw}{w}+\int_{1}^{\infty}\frac
{\cos\left(  2T\log w\right)  }{\left(  1+e^{tw^{-1}}\right)  \left(
1+e^{tw}\right)  }\frac{dw}{w}%
\]
and substitution $w=\frac{1}{v}$ in the last integral results in%
\begin{equation}
H_{T}\left(  t\right)  =\int_{1}^{\infty}\frac{\cos\left(  2T\log v\right)
}{\left(  1+e^{tv^{-1}}\right)  \left(  1+e^{tv}\right)  }\frac{dv}{v}
\label{I_T(t)_integrals_invariant_1/v}%
\end{equation}
After substitution $x=\log v$ in (\ref{I_T(t)_integrals_invariant_1/v}), we
obtain our cosine transform%
\begin{equation}
H_{T}\left(  t\right)  =\int_{0}^{\infty}\frac{\cos\left(  2Tx\right)
}{\left(  1+e^{te^{x}}\right)  \left(  1+e^{te^{-x}}\right)  }dx
\label{I_T(t)_integral_absEtaGamma}%
\end{equation}
The cosine transform (\ref{I_T(t)_integral_absEtaGamma}) illustrates that
$H_{T}\left(  t\right)  =H_{-T}\left(  t\right)  $ is even in $T$. Hence, we
confine the sequel to real $T\geq0$ without loss of generality.

The integral $H_{T}\left(  t\right)  $ in (\ref{I_T(t)_integral_absEtaGamma})
shows that (\ref{abs_eta(s)Gamma(s)_Mellin}) becomes, for real $\sigma>0$ and
all real $T$,%
\begin{equation}
\left\vert \eta\left(  \sigma+iT\right)  \Gamma\left(  \sigma+iT\right)
\right\vert ^{2}=4\int_{0}^{\infty}t^{2\sigma-1}H_{T}\left(  t\right)  dt
\label{abs_eta(s)Gamma(s)_Mellin_I_T(t)_integral}%
\end{equation}

\subsection{Asymptotic regimes of $H_{T}\left(  t\right)  $}

\label{sec_asymptotic_regimes_HT(t)}For fixed $T\geq0$, we investigate the
behavior of $H_{T}\left(  t\right)  $ for (i) large and (ii) small real
$t\geq0$.

\subsubsection{The exponential decay of $H_{T}\left(  t\right)  $ for large
$t$}

\label{sec_expon_decay_IT(t)}With the formula for any function $f\left(
k,n\right)  $, defined on the integers $k$ and $n$,%

\begin{equation}
\sum_{k=1}^{\infty}\sum_{n=1}^{\infty}f\left(  k,n\right)  =\sum_{k=1}%
^{\infty}f\left(  k,k\right)  +\sum_{k=1}^{\infty}\sum_{n=1}^{k-1}\left(
f\left(  k,n\right)  +f\left(  n,k\right)  \right)  \label{double_sum_summed}%
\end{equation}
we write (\ref{def_H_T(t)}) as%
\begin{align*}
H_{T}\left(  t\right)   &  =\sum_{k=1}^{\infty}\sum_{n=1}^{\infty}\left(
-1\right)  ^{n+k}\left(  \frac{k}{n}\right)  ^{iT}K_{2iT}\left(  2t\sqrt
{nk}\right) \\
&  =\sum_{k=1}^{\infty}K_{2iT}\left(  2tk\right)  +\sum_{k=1}^{\infty}%
\sum_{n=1}^{k-1}\left(  -1\right)  ^{n+k}\left(  \left(  \frac{k}{n}\right)
^{iT}+\left(  \frac{n}{k}\right)  ^{iT}\right)  K_{2iT}\left(  2t\sqrt
{nk}\right)
\end{align*}
Using $\left(  \frac{k}{n}\right)  ^{iT}+\left(  \frac{n}{k}\right)
^{iT}=\left(  \frac{k}{n}\right)  ^{iT}+\left(  \frac{k}{n}\right)
^{-iT}=e^{iT\log\frac{k}{n}}+e^{-iT\log\frac{k}{n}}=2\cos\left(  T\log\frac
{k}{n}\right)  $, it holds that%
\begin{equation}
H_{T}\left(  t\right)  =\sum_{k=1}^{\infty}K_{2iT}\left(  2tk\right)
+2\sum_{k=1}^{\infty}\sum_{n=1}^{k-1}\left(  -1\right)  ^{n+k}\cos\left(
T\log\frac{k}{n}\right)  K_{2iT}\left(  2t\sqrt{nk}\right)
\label{I_T(t)_sum_modified_BesselK}%
\end{equation}
The large $t$-asymptotic of $H_{T}\left(  t\right)  $ in
(\ref{I_T(t)_sum_modified_BesselK}) follows, for all $\nu$ and large $z$, from
the asymptotics \cite[9.7.2]{Abramowitz},\cite[10.40.2]{Olver}, \cite{Watson}
of the modified Bessel function%
\[
K_{\nu}(z)=\sqrt{\frac{\pi}{2z}}e^{-z}\left(  1+O\left(  \frac{1}{z}\right)
\right)
\]
where the right-hand side is, to first order in $z$, independent of the
complex parameter $\nu$. Hence, (\ref{I_T(t)_sum_modified_BesselK}) becomes
for large $t$%
\begin{equation}
H_{T}\left(  t\right)  =\frac{1}{2}\sqrt{\frac{\pi}{t}}\left(  1+O\left(
\frac{1}{t}\right)  \right)  \sum_{k=1}^{\infty}\left(  \frac{e^{-2tk}}%
{\sqrt{k}}+2\sum_{n=1}^{k-1}\frac{\left(  -1\right)  ^{n+k}\cos\left(
T\log\frac{k}{n}\right)  }{\left(  nk\right)  ^{\frac{1}{4}}}e^{-2t\sqrt{nk}%
}\right)  \label{I_T(t)_large_t_Bessel_expansion}%
\end{equation}

\textbf{In summary}, for very large $t$, the $k=1$ term in
(\ref{I_T(t)_large_t_Bessel_expansion}) shows that\footnote{The Integral Mean
Value theorem \cite[p. 322]{Hardy_pure_math} tells that there exist a
$\varphi\left(  t,T\right)  \in(0,\infty)$, depending on $t$ and $T$, so that
(\ref{I_T(t)_integral_absEtaGamma}) equals%
\[
H_{T}\left(  t\right)  =\int_{0}^{\infty}\frac{\cos\left(  2Tx\right)
}{\left(  1+e^{te^{x}}\right)  \left(  1+e^{te^{-x}}\right)  }dx=\frac
{\cos\left(  2T\varphi\left(  t,T\right)  \right)  }{1+e^{te^{-\varphi\left(
t,T\right)  }}}\int_{0}^{\infty}\frac{dx}{1+e^{te^{x}}}%
\]
Thus, we find that%
\[
H_{T}\left(  t\right)  =\frac{\cos\left(  2T\varphi\left(  t,T\right)
\right)  }{1+e^{te^{-\varphi\left(  t,T\right)  }}}\int_{t}^{\infty}\frac
{1}{u}\frac{du}{1+e^{u}}%
\]
Hence, for all $T$, the function $H_{T}\left(  t\right)  $ decreases at least
exponentially fast with $t$, because $\int_{t}^{\infty}\frac{1}{u}\frac
{du}{1+e^{u}}<e^{-t}$. The extreme $\varphi\left(  t,T\right)  \rightarrow
\infty$ can be excluded, which means that $te^{-\varphi\left(  t,T\right)
}>0$. Thus, for large $t$, we find that%
\[
\left\vert H_{T}\left(  t\right)  \right\vert \simeq e^{-te^{-\varphi\left(
t,T\right)  }}\int_{t}^{\infty}\frac{1}{u}\frac{du}{1+e^{u}}<\frac
{e^{-t\left(  1+e^{-\varphi\left(  t,T\right)  }\right)  }}{t}%
\]
which indicates that the exponential decay $\alpha_{T}=1+e^{-\varphi\left(
t,T\right)  }$ lies in the interval $\left[  1,2\right]  $, which is confirmed
by numerical results. The other extreme $\varphi\left(  t,T\right)  =0$
corresponds an exponential decay of 2 as in
(\ref{H_T(t)_very_large_t_asymptotic}).}%
\begin{equation}
H_{T}\left(  t\right)  =\frac{1}{2}\sqrt{\frac{\pi}{t}}e^{-2t}\left(
1+O\left(  \frac{1}{t}\right)  \right)  \label{H_T(t)_very_large_t_asymptotic}%
\end{equation}

\subsubsection{The small $t$-regime of $H_{T}\left(  t\right)  $}

\label{sec_small_t_HT(t)}From (\ref{I_T(t)_integral_absEtaGamma}), it follows
immediately that%
\[
H_{T}\left(  0\right)  =\lim_{t\rightarrow0}\int_{0}^{\infty}\frac{\cos\left(
2Tx\right)  }{\left(  1+e^{te^{x}}\right)  \left(  1+e^{te^{-x}}\right)
}dx=\frac{1}{4}\int_{0}^{\infty}\cos\left(  2Tx\right)  dx
\]
Thus, the value of the real function $H_{T}\left(  t\right)  $ at $t=0$,
\begin{equation}
H_{T}\left(  0\right)  =\frac{\lim_{x\rightarrow\infty}\sin\left(  2Tx\right)
}{8T} \label{H_T(0)}%
\end{equation}
is not defined, but bounded.

For small real values of $t>0$, Christoph Pieck\footnote{Private
Communication.} has found, by inverse Mellin transformation
(\ref{Inverse_Mellin_H_T(t)}) of a formal extension of
(\ref{abs_eta(s)Gamma(s)_Mellin_I_T(t)_integral}), a nice series expansion for
$H_{T}\left(  t\right)  $, computed in Appendix
\ref{sec_inverse_Mellin_transform}, which is convergent for $0<t<\pi$ and for
$T>0$,%
\begin{equation}
H_{T}\left(  t\right)  =-\frac{\operatorname{Re}\left[  \left(  \frac{\pi}%
{t}\right)  ^{2iT}\Lambda_{1}\left(  T\right)  \right]  }{2\cosh\left(  \pi
T\right)  }+\frac{1}{2\sinh\pi T}\sum_{m=1}^{\infty}\operatorname{Im}\left[
\left(  \frac{\pi}{t}\right)  ^{2iT}\Lambda_{2m}\left(  T\right)  \right]
c_{m}\left(  \frac{t^{2}}{2\pi}\right)  ^{2m-1}
\label{Taylor_almost_expansion_H_T(t)}%
\end{equation}
where%
\begin{equation}
\Lambda_{k}\left(  T\right)  =\left(  1-2^{2iT-k}\right)  \zeta(k-2iT)
\label{def_Lambda_k}%
\end{equation}
and where $c_{m}=2\left(  2^{2m}-1\right)  \frac{\zeta\left(  2m\right)  }%
{\pi^{2m}}$ is the $m$-th Taylor coefficient of Taylor series of $\tan\left(
z\right)  =\sum_{m=1}^{\infty}c_{m}z^{2m-1}$ in (\ref{Taylor_serires_tan(x)})
around $z_{0}=0$, convergent for $\left\vert z\right\vert <\frac{\pi}{2}$.

If $T=0$, then double poles occur in the inverse Mellin transform\footnote{If
$T=0$, then the Mellin transform (\ref{Mellin_H_T(t)_Christoph_Pieck})
simplifies to%
\begin{equation}
\left(  \eta\left(  z\right)  \Gamma\left(  z\right)  \right)  ^{2}=4\int
_{0}^{\infty}t^{2z-1}\left(  \int_{0}^{1}\frac{1}{\left(  1+e^{tv^{-1}%
}\right)  \left(  1+e^{tv}\right)  }\frac{dv}{v}\right)  dt=4\int_{0}^{\infty
}t^{2s-1}H_{0}\left(  t\right)  dt \label{Square_eta(s)_[0,1]_interval}%
\end{equation}
} (\ref{Inverse_Mellin_H_T(t)}), which give rise to $\log t$ terms in the
expansion,%
\begin{equation}
H_{0}\left(  t\right)  =\frac{1}{4}\log\left(  \frac{\pi}{2t}\right)
-\frac{\gamma}{4}+\frac{1}{\pi}\sum_{m=1}^{\infty}\left\{
\begin{array}
[c]{c}%
\log\left(  \frac{\pi}{t}\right)  \left(  1-2^{2m}\right)  \zeta(2m)\\
-2^{-2m}\left(  \log2\right)  \zeta(2m)-\left(  1-2^{2m}\right)  \zeta
^{\prime}(2m)
\end{array}
\right\}  c_{m}\left(  \frac{t^{2}}{2\pi}\right)  ^{2m-1}
\label{Taylor_almost_expansion_H_0(t)}%
\end{equation}

\textbf{In summary}, only if $T=0$, then there is a logarithmic singularity at
$t\rightarrow0^{+}$. For $T>0$ and in the small $t\rightarrow0^{+}$ regime,
the function $H_{T}\left(  t\right)  $ in
(\ref{Taylor_almost_expansion_H_T(t)}) widely oscillates, boundedly though
with amplitude $\frac{\operatorname{Re}\left[  \left(  1-2^{-1+2iT}\right)
\zeta(1-2iT)\right]  }{2\cosh\left(  \pi T\right)  }$. The other limit in
(\ref{H_T(0)}), also bounded for $T>0$, is different, in particular as a
function of $T$: an order $O\left(  \frac{1}{T}\right)  $ versus $O\left(
T^{\varepsilon}e^{-\pi T}\right)  $! The logarithmic $t$-scaling law
(\ref{Taylor_almost_expansion_H_0(t)}) as well as
(\ref{Taylor_almost_expansion_H_T(t)}) and the incompatibility of
(\ref{H_T(0)}) and $-\frac{\lim_{t\rightarrow0^{+}}\operatorname{Re}\left[
\left(  \frac{\pi}{t}\right)  ^{2iT}\left(  1-2^{-1+2iT}\right)
\zeta(1-2iT)\right]  }{2\cosh\left(  \pi T\right)  }$ show that the point
$t=0$ in (\ref{H_T(0)}) is an isolated, special point and that $H_{T}\left(
t\right)  $ is discontinuous in $t=0$.

\subsection{Complex integral for $H_{T}\left(  t\right)  $}

\label{sec_I_T(t)_as_complex_integral}Since the integrand in
(\ref{I_T(t)_integral_absEtaGamma}) is even in $x$ for real $t\geq0$, we can
write%
\[
H_{T}\left(  t\right)  =\frac{1}{2}\int_{-\infty}^{\infty}\frac{\cos\left(
2Tx\right)  }{\left(  1+e^{te^{-x}}\right)  \left(  1+e^{te^{x}}\right)
}dx=\frac{1}{2}\operatorname{Re}\int_{-\infty}^{\infty}\frac{e^{i2Tx}}{\left(
1+e^{te^{-x}}\right)  \left(  1+e^{te^{x}}\right)  }dx
\]
In addition, since an odd function integrated over an even interval is zero,%
\[
\int_{-\infty}^{\infty}\frac{\sin\left(  2Tx\right)  }{\left(  1+e^{te^{-x}%
}\right)  \left(  1+e^{te^{x}}\right)  }dx=0
\]
we also find that%
\begin{equation}
H_{T}\left(  t\right)  =\frac{1}{2}\int_{-\infty}^{\infty}\frac{e^{i2Tx}%
}{\left(  1+e^{te^{-x}}\right)  \left(  1+e^{te^{x}}\right)  }dx
\label{I_T(t)_integral_absEtaGamma_complex_real_axis}%
\end{equation}
In other words, the real part is not needed.

\subsubsection{Finite rectangular contour with length $\xi$}

Let us consider the complex integral $\int_{C}\frac{e^{i2Tz}}{\left(
1+e^{te^{-z}}\right)  \left(  1+e^{te^{z}}\right)  }dz$ for real $t>0$ and
real $T\geq0$, where the contour $C$ is a rectangle $C_{R\left(  \xi
,\varsigma\right)  }$ with corner point coordinates $\left(  \xi,0\right)
,\left(  \xi,\varsigma\right)  ,\left(  -\xi,\varsigma\right)  $ and $\left(
-\xi,0\right)  $ in the complex $z$-plane,%
\begin{align*}
\int_{C_{R\left(  \xi,\varsigma\right)  }}\frac{e^{i2Tz}}{\left(
1+e^{te^{-z}}\right)  \left(  1+e^{te^{z}}\right)  }dz  &  =\int_{-\xi}^{\xi
}\frac{e^{i2Tx}}{\left(  1+e^{te^{-x}}\right)  \left(  1+e^{te^{x}}\right)
}dx+i\int_{0}^{\varsigma}\frac{e^{i2T\left(  \xi+iy\right)  }}{\left(
1+e^{te^{-\left(  \xi+iy\right)  }}\right)  \left(  1+e^{te^{\left(
\xi+iy\right)  }}\right)  }dy\\
&  +\int_{\xi}^{-\xi}\frac{e^{i2T\left(  x+i\varsigma\right)  }}{\left(
1+e^{te^{-\left(  x+i\varsigma\right)  }}\right)  \left(  1+e^{te^{\left(
x+i\varsigma\right)  }}\right)  }dx+i\int_{\varsigma}^{0}\frac{e^{i2T\left(
-\xi+iy\right)  }}{\left(  1+e^{te^{-\left(  -\xi+iy\right)  }}\right)
\left(  1+e^{te^{\left(  -\xi+iy\right)  }}\right)  }dy
\end{align*}
We simplify the individual integrals along line segments:%
\begin{align*}
\int_{C_{R\left(  \xi,\varsigma\right)  }}\frac{e^{i2Tz}}{\left(
1+e^{te^{-z}}\right)  \left(  1+e^{te^{z}}\right)  }dz  &  =\int_{-\xi}^{\xi
}\frac{e^{i2Tx}}{\left(  1+e^{te^{-x}}\right)  \left(  1+e^{te^{x}}\right)
}dx-e^{-2T\varsigma}\int_{-\xi}^{\xi}\frac{e^{i2Tx}}{\left(  1+e^{\left(
te^{-i\varsigma}\right)  e^{-x}}\right)  \left(  1+e^{\left(  te^{i\varsigma
}\right)  e^{x}}\right)  }dx\\
&  +i\int_{0}^{\varsigma}\frac{e^{i2T\xi}e^{-2Ty}}{\left(  1+e^{te^{-\xi
}e^{-iy}}\right)  \left(  1+e^{te^{\xi}e^{iy}}\right)  }dy-i\int
_{0}^{\varsigma}\frac{e^{-i2T\xi}e^{-2Ty}}{\left(  1+e^{te^{-\xi}e^{iy}%
}\right)  \left(  1+e^{te^{\xi}e^{-iy}}\right)  }dy
\end{align*}
The last two integrals are complex conjugates. Hence, we can further simplify,%
\begin{align}
\int_{C_{R\left(  \xi,\varsigma\right)  }}\frac{e^{i2Tz}}{\left(
1+e^{te^{-z}}\right)  \left(  1+e^{te^{z}}\right)  }dz  &  =\int_{-\xi}^{\xi
}\frac{e^{i2Tx}}{\left(  1+e^{te^{-x}}\right)  \left(  1+e^{te^{x}}\right)
}dx-e^{-2T\varsigma}\int_{-\xi}^{\xi}\frac{e^{i2Tx}}{\left(  1+e^{\left(
te^{-i\varsigma}\right)  e^{-x}}\right)  \left(  1+e^{\left(  te^{i\varsigma
}\right)  e^{x}}\right)  }dx\nonumber\\
&  -2\operatorname{Im}\left(  e^{i2T\xi}\int_{0}^{\varsigma}\frac{e^{-2Ty}%
}{\left(  1+e^{te^{-\xi}e^{-iy}}\right)  \left(  1+e^{te^{\xi}e^{iy}}\right)
}dy\right)  \label{I_T(t)_finite_rectangle}%
\end{align}

We define the finite $\xi$-range integral in (\ref{I_T(t)_finite_rectangle})
by%
\begin{equation}
H_{T}\left(  t;\xi\right)  =\frac{1}{2}\int_{-\xi}^{\xi}\frac{e^{i2Tx}%
}{\left(  1+e^{te^{-x}}\right)  \left(  1+e^{te^{x}}\right)  }dx=\int_{0}%
^{\xi}\frac{\cos\left(  2Tx\right)  }{\left(  1+e^{te^{-x}}\right)  \left(
1+e^{te^{x}}\right)  }dx \label{def_H_T(t;xi)}%
\end{equation}
which clearly obeys $\lim_{\xi\rightarrow\infty}H_{T}\left(  t;\xi\right)
=H_{T}\left(  t\right)  $ as well as, after choosing $\varsigma=2\pi$ in
(\ref{I_T(t)_finite_rectangle}),%
\begin{equation}
H_{T}\left(  t;\xi\right)  =\frac{\int_{C_{R}\left(  \xi,2\pi\right)  }%
\frac{e^{i2Tz}}{\left(  1+e^{te^{-z}}\right)  \left(  1+e^{te^{z}}\right)
}dz}{2\left(  1-e^{-2T\pi}\right)  \left(  1+e^{-2T\pi}\right)  }%
+\frac{\operatorname{Im}\left(  e^{i2T\xi}\int_{0}^{2\pi}\frac{e^{-2Ty}%
}{\left(  1+e^{te^{-\xi}e^{-iy}}\right)  \left(  1+e^{te^{\xi}e^{iy}}\right)
}dy\right)  }{\left(  1-e^{-4T\pi}\right)  }\nonumber
\end{equation}
After substituting the residue sums
(\ref{residue_sum_complex_integral_finite_H_T(t)_exact}), computed in Appendix
\ref{sec_residues_contour_int_finite_rectangle}, recalling that $K_{\xi
}\left(  t\right)  =\left\lfloor \frac{1}{2}\left(  \frac{t}{\pi}e^{\xi
}-1\right)  \right\rfloor $ in (\ref{K_xi}), we obtain%
\begin{align*}
H_{T}\left(  t;\xi\right)   &  =\frac{-e^{-T\pi}\sum_{k=0}^{K_{\xi}\left(
t\right)  }\frac{\cos\left(  2T\log\left(  \frac{\pi}{t}\left\vert
2k+1\right\vert \right)  \right)  }{\left(  2k+1\right)  }}{\left(
1+e^{-2T\pi}\right)  }+\frac{e^{-T\pi}\sum_{k=0}^{K_{\xi}\left(  t\right)
}\frac{\sin\left(  2T\log\left(  \frac{\pi}{t}\left\vert 2k+1\right\vert
\right)  \right)  \tan\left(  \frac{t^{2}}{2\pi\left\vert 2k+1\right\vert
}\right)  }{\left(  2k+1\right)  }}{\left(  1-e^{-2T\pi}\right)  }\\
&  \hspace{0.5cm}+\frac{\operatorname{Im}\left(  e^{i2T\xi}\int_{0}^{2\pi
}\frac{e^{-2Ty}}{\left(  1+e^{te^{-\xi}e^{-iy}}\right)  \left(  1+e^{te^{\xi
}e^{iy}}\right)  }dy\right)  }{\left(  1-e^{-4T\pi}\right)  }%
\end{align*}

\textbf{In summary}, with $\frac{2e^{-T\pi}}{\left(  1+e^{-2T\pi}\right)
}=\frac{2}{e^{T\pi}+e^{-T\pi}}=\frac{1}{\cosh\left(  T\pi\right)  }$ and
$\frac{e^{-T\pi}}{\left(  1-e^{-2T\pi}\right)  }=\frac{1}{2\sinh\left(
T\pi\right)  }$, the finite range companion $H_{T}\left(  t;\xi\right)  $ of
$H_{T}\left(  t\right)  $ is, for real $t>0$, $\xi>0$ and\footnote{The limit
$T\rightarrow0$ of (\ref{I_T(t)_Finite_Rectangle_contour_residues}) is%
\begin{align}
2H_{0}\left(  t;\xi\right)   &  =\int_{-\xi}^{\xi}\frac{dx}{\left(
1+e^{te^{-x}}\right)  \left(  1+e^{te^{x}}\right)  }=-\sum_{k=0}^{\left\lfloor
\frac{1}{2}\left(  \frac{t}{\pi}e^{\xi}-1\right)  \right\rfloor }\frac
{1}{\left(  2k+1\right)  }+\frac{2}{\pi}\sum_{k=0}^{\left\lfloor \frac{1}%
{2}\left(  \frac{t}{\pi}e^{\xi}-1\right)  \right\rfloor }\frac{\log\left(
\frac{\pi}{t}\left\vert 2k+1\right\vert \right)  \tan\left(  \frac{t^{2}}%
{2\pi\left\vert 2k+1\right\vert }\right)  }{\left(  2k+1\right)  }\nonumber\\
&  \hspace{0.5cm}+\frac{\xi}{\pi}\int_{0}^{2\pi}\frac{dy}{\left(
1+e^{te^{-\xi}e^{-iy}}\right)  \left(  1+e^{te^{\xi}e^{iy}}\right)  }+\frac
{1}{\pi i}\int_{0}^{2\pi}\frac{\left(  \pi-y\right)  dy}{\left(
1+e^{te^{-\xi}e^{-iy}}\right)  \left(  1+e^{te^{\xi}e^{iy}}\right)  }
\label{I_0(t)_Finite_Rectangle_contour_residues_T=0}%
\end{align}
} $T>0$,
\begin{align}
H_{T}\left(  t;\xi\right)   &  =-\frac{\sum_{k=0}^{\left\lfloor \frac{1}%
{2}\left(  \frac{t}{\pi}e^{\xi}-1\right)  \right\rfloor }\frac{\cos\left(
2T\log\left(  \frac{\pi}{t}\left\vert 2k+1\right\vert \right)  \right)
}{\left(  2k+1\right)  }}{2\cosh\left(  T\pi\right)  }+\frac{\sum
_{k=0}^{\left\lfloor \frac{1}{2}\left(  \frac{t}{\pi}e^{\xi}-1\right)
\right\rfloor }\frac{\sin\left(  2T\log\left(  \frac{\pi}{t}\left\vert
2k+1\right\vert \right)  \right)  \tan\left(  \frac{t^{2}}{2\pi\left\vert
2k+1\right\vert }\right)  }{\left(  2k+1\right)  }}{2\sinh\left(  T\pi\right)
}\nonumber\\
&  \hspace{0.5cm}+\frac{\operatorname{Im}\left(  e^{i2T\xi}\int_{0}^{2\pi
}\frac{e^{-2Ty}}{\left(  1+e^{te^{-\xi}e^{-iy}}\right)  \left(  1+e^{te^{\xi
}e^{iy}}\right)  }dy\right)  }{\left(  1-e^{-4T\pi}\right)  }
\label{I_T(t)_Finite_Rectangle_contour_residues}%
\end{align}

Expression (\ref{I_T(t)_Finite_Rectangle_contour_residues}) of the function
$H_{T}\left(  t;\xi\right)  $ is derived under the condition that the real,
positive parameter $t$ generates a simple pole: thus we must exclude (i) the
case $t=0$ (no poles enclosed) as well as (ii) the positive values $t\neq
\pi\sqrt{\left(  2k+1\right)  \left(  2l+1\right)  }$, implying that we
exclude the real $t$ value satisfying $\frac{t^{2}}{2\pi\left\vert
2k+1\right\vert }=\frac{\pi}{2}\left(  1+2l\right)  $ at which $\tan\left(
\frac{t^{2}}{2\pi\left\vert 2k+1\right\vert }\right)  \rightarrow\pm\infty$.
Since the left-hand side (\ref{def_H_T(t;xi)}) of
(\ref{I_T(t)_Finite_Rectangle_contour_residues}) is continuous in $t$, there
are no singularities in $t$. We observe that the left-hand side as well as the
last term at the right-hand side rapidly tends for increasing $\xi$ to its
limit $\xi\rightarrow\infty$, due to the double exponential. Only $\xi$ around
5 provides already a very high accuracy\footnote{Formula
(\ref{I_T(t)_Finite_Rectangle_contour_residues}) was numerically tested for
small $t$ and $T$ in the range $[1,15]$ and $0\leq\xi\leq14$.}. The
importance\footnote{The observation is in line with Theorem 13.3 in \cite[p.
329]{Titchmarshzeta}: \emph{A necessary and sufficient condition for the truth
of the Lindel\"{o}f hypothesis is that, for every positive integer }$k$\emph{
and }$\operatorname{Re}(s)>\frac{1}{2}$\emph{, }%
\[
\zeta^{k}\left(  s\right)  =\sum_{n\leq t^{\delta}}\frac{d_{k}\left(
n\right)  }{n^{s}}+O\left(  t^{-\lambda}\right)  \hspace{1cm}\left(
t>0\right)
\]
\emph{where }$\delta$\emph{ is any given positive number less than 1, and
}$\lambda$\emph{ is function of }$k,$\emph{ }$\operatorname{Re}(s)$\emph{ and
}$\delta$\emph{.}} of the the fast convergence in $\xi$ lies at the right-hand
side of (\ref{I_T(t)_Finite_Rectangle_contour_residues}): although the number
of terms $K_{\xi}\left(  t\right)  =\left\lfloor \frac{1}{2}\left(  \frac
{t}{\pi}e^{\xi}-1\right)  \right\rfloor $ is exponentially increasing with
$\xi$, a finite $\xi$ results in a finite number of terms, gives sufficient
accuracy and avoids divergence the first series when $\xi\rightarrow\infty$.
We return to this inconvenience in the next Section \ref{sec_limit_xi_infty}.

\subsubsection{The limit $\xi\rightarrow\infty$ in
(\ref{I_T(t)_Finite_Rectangle_contour_residues})}

\label{sec_limit_xi_infty}When $\xi\rightarrow\infty$, the right-hand side
integral (\ref{I_T(t)_Finite_Rectangle_contour_residues}) produces our
integral (\ref{I_T(t)_integral_absEtaGamma_complex_real_axis}) of interest,%
\[
H_{T}\left(  t\right)  =-\frac{\sum_{k=0}^{\infty}\frac{\cos\left(
2T\log\left(  \frac{\pi}{t}\left\vert 2k+1\right\vert \right)  \right)
}{\left(  2k+1\right)  }}{2\cosh\left(  T\pi\right)  }+\frac{\sum
_{k=0}^{\infty}\frac{\sin\left(  2T\log\left(  \frac{\pi}{t}\left\vert
2k+1\right\vert \right)  \right)  \tan\left(  \frac{t^{2}}{2\pi\left\vert
2k+1\right\vert }\right)  }{\left(  2k+1\right)  }}{2\sinh\left(  T\pi\right)
}+\lim_{\xi\rightarrow\infty}L_{T}\left(  t;\xi\right)
\]
where the last term is%
\begin{equation}
L_{T}\left(  t;\xi\right)  =\frac{\operatorname{Im}\left(  e^{i2T\xi}\int
_{0}^{2\pi}\frac{e^{-2Ty}}{\left(  1+e^{te^{-\xi}e^{-iy}}\right)  \left(
1+e^{te^{\xi}e^{iy}}\right)  }dy\right)  }{\left(  1-e^{-4T\pi}\right)  }
\label{def_L_T(t,xi)_integral}%
\end{equation}

Invoking the properties of $g_{t}\left(  z\right)  $ in Appendix
\ref{sec_properties_function_g_t(z)}, we compute the limit $\xi\rightarrow
\infty$ of the last term (\ref{def_L_T(t,xi)_integral}),%
\begin{align*}
\left(  1-e^{-4T\pi}\right)  L_{T}\left(  t;\infty\right)   &  =\lim
_{\xi\rightarrow\infty}\operatorname{Im}e^{i2T\xi}\int_{0}^{2\pi}%
\frac{e^{-2Ty}}{\left(  1+e^{te^{-\xi}e^{-iy}}\right)  \left(  1+e^{te^{\xi
}e^{iy}}\right)  }dy\\
&  =\lim_{\xi\rightarrow\infty}\operatorname{Im}e^{i2T\xi}\int_{0}^{2\pi}%
\frac{e^{-2Ty}}{\lim_{\xi\rightarrow\infty}\left(  1+e^{te^{-\xi}e^{-iy}%
}\right)  \left(  1+e^{te^{\xi}e^{iy}}\right)  }dy\\
&  =\lim_{\xi\rightarrow\infty}\frac{\operatorname{Im}e^{i2T\xi}}{2}%
\int_{\frac{1}{2}\pi}^{\frac{3}{2}\pi}e^{-2Ty}dy=\lim_{\xi\rightarrow\infty
}\operatorname{Im}\frac{e^{i2T\xi}}{4T}\left(  e^{-T\pi}-e^{-3T\pi}\right)
\end{align*}
Hence, with $\frac{e^{-T\pi}-e^{-3T\pi}}{\left(  1-e^{-4T\pi}\right)  }%
=\frac{e^{-T\pi}\left(  1-e^{-2T\pi}\right)  }{\left(  1-e^{-2T\pi}\right)
\left(  1+e^{-2T\pi}\right)  }=\frac{1}{2\cosh\left(  T\pi\right)  }$, we
obtain, for $t>0$ and $T\geq0$, that%
\begin{equation}
L_{T}\left(  t;\infty\right)  =\frac{\lim_{\xi\rightarrow\infty}%
\operatorname{Im}\left(  e^{i2T\xi}\int_{0}^{2\pi}\frac{e^{-2Ty}}{\left(
1+e^{te^{-\xi}e^{-iy}}\right)  \left(  1+e^{te^{\xi}e^{iy}}\right)
}dy\right)  }{\left(  1-e^{-4T\pi}\right)  }=\frac{\lim_{\xi\rightarrow\infty
}\sin\left(  2T\xi\right)  }{8T\cosh\left(  T\pi\right)  }=\frac{H_{T}\left(
0\right)  }{\cosh\left(  T\pi\right)  } \label{H_T(t)_closure_term}%
\end{equation}
where $\lim_{\xi\rightarrow\infty}\sin\left(  2T\xi\right)  $ in the
right-hand side is not defined, but bounded for all $T$ and the last equality
follows from (\ref{H_T(0)}).

\textbf{In summary}, the finite range function $H_{T}\left(  t;\xi\right)  $
in (\ref{I_T(t)_Finite_Rectangle_contour_residues}), which is valid for all
positive $t\neq$ $\pi\sqrt{\left\vert 2k+1\right\vert \left\vert
2l+1\right\vert }$ with simple poles of $g_{t}\left(  z\right)  $ and $T>0$
and thus excludes that $\tan\left(  \frac{t^{2}}{2\pi\left\vert
2k+1\right\vert }\right)  \rightarrow\infty$, simplifies for $\xi
\rightarrow\infty$ to%
\begin{equation}
H_{T}\left(  t\right)  =\frac{\lim_{\xi\rightarrow\infty}\sin\left(
2T\xi\right)  }{8T\cosh\left(  T\pi\right)  }-\frac{\sum_{k=0}^{\infty}%
\frac{\cos\left(  2T\log\left(  \frac{\pi}{t}\left\vert 2k+1\right\vert
\right)  \right)  }{2k+1}}{2\cosh\left(  T\pi\right)  }+\frac{\sum
_{k=0}^{\infty}\frac{\sin\left(  2T\log\left(  \frac{\pi}{t}\left\vert
2k+1\right\vert \right)  \right)  \tan\left(  \frac{t^{2}}{2\pi\left\vert
2k+1\right\vert }\right)  }{2k+1}}{2\sinh\left(  T\pi\right)  }
\label{I_T(t)_integral_absEtaGamma_residue_sums}%
\end{equation}

The first term in (\ref{I_T(t)_integral_absEtaGamma_residue_sums}) also equals
$\frac{H_{T}\left(  0\right)  }{\cosh\left(  T\pi\right)  }$ by
(\ref{H_T(t)_closure_term}) and illustrates that the case $t=0$ must be
excluded, else (\ref{I_T(t)_integral_absEtaGamma_residue_sums}) produces an
inconsistency (similar to the incompatibility of the two forms for
$H_{T}\left(  0\right)  $ in Section \ref{sec_small_t_HT(t)}).

We observe in (\ref{I_T(t)_integral_absEtaGamma_residue_sums}) the annoying
fact that the left-hand side is well-defined for $t>0$, whereas the right-hand
side contains the undefined $\lim_{\xi\rightarrow\infty}\sin\left(
2T\xi\right)  $, which lies in the interval $\left[  -1,1\right]  $ and is
independent of $t$. The last series in
(\ref{I_T(t)_integral_absEtaGamma_residue_sums}) converges absolutely, as
shown in Appendix \ref{sec_sin_tan_k_series_HT(t)}, whereas the first sum does
not converge! The first $k$-sum in
(\ref{I_T(t)_integral_absEtaGamma_residue_sums}) \textquotedblleft
converges\textquotedblright\ extremely slowly towards an oscillatory regime,
which explains the appearance of the first term in
(\ref{I_T(t)_integral_absEtaGamma_residue_sums}) as a kind of compensation to
reach a well-defined left-hand side for $t>0$. In fact, Appendix
\ref{sec_sin_tan_k_series_HT(t)} demonstrates that%
\begin{equation}
\operatorname{Re}\left[  \left(  \frac{\pi}{t}\right)  ^{2iT}\left(
1-2^{-1+2iT}\right)  \zeta(1-2iT)\right]  =\sum_{k=0}^{\infty}\frac
{\cos\left(  2T\log\left(  \frac{\pi}{t}\left\vert 2k+1\right\vert \right)
\right)  }{2k+1}-\frac{\lim_{\xi\rightarrow\infty}\sin\left(  2T\xi\right)
}{4T} \label{Zeta(1-2iT)_divergent_series}%
\end{equation}
which resolves computations with the non-convergent series at the right-hand
side in (\ref{Zeta(1-2iT)_divergent_series}). For $s=1+iT$, the series
$\sum_{k=0}^{\infty}\frac{1}{\left(  2k+1\right)  ^{1-2Ti}}$ does not converge
(see e.g. \cite[Chapter III]{Titchmarshzeta}), but is of order $O\left(
T^{\varepsilon}\right)  $, where $\varepsilon>0$ is an arbitrarily small real
number. The specified order $O\left(  T^{\varepsilon}\right)  $ for large $T$
of (\ref{Zeta(1-2iT)_divergent_series}) is important for an order
computation\footnote{In fact, for $\sigma>1$, the absolutely converging
Dirichlet series
\[
\zeta\left(  \sigma+iT\right)  =\sum_{k=1}^{\infty}\frac{1}{k^{\sigma+iT}%
}=\lim_{K\rightarrow\infty}\sum_{k=1}^{K}\frac{e^{-iT\log k}}{k^{\sigma}%
}=1+\lim_{K\rightarrow\infty}\sum_{k=2}^{K}\frac{\cos\left(  T\log k\right)
}{k^{\sigma}}-i\lim_{K\rightarrow\infty}\sum_{k=1}^{K}\frac{\sin\left(  T\log
k\right)  }{k^{\sigma}}%
\]
exhibits a same kind of oscillatory behavior in the finite sums when
$T\rightarrow\infty$, so that $\lim_{T\rightarrow\infty}\zeta\left(
\sigma+iT\right)  $ does not exist for $\sigma>1$ either, but is bounded by
$\zeta\left(  \sigma\right)  $ in contrast to the unbounded regime
$\zeta\left(  1+iT\right)  $ for $\sigma=1$.} later in Section
\ref{sec_Large_T_estimate_abseta}.

\textbf{In summary}, after introducing (\ref{Zeta(1-2iT)_divergent_series})
and the definition (\ref{def_Lambda_k}) of $\Lambda_{k}\left(  T\right)
=\left(  1-2^{2iT-k}\right)  \zeta(k-2iT)$ into
(\ref{I_T(t)_integral_absEtaGamma_residue_sums}), we obtain,%
\begin{equation}
H_{T}\left(  t\right)  =-\frac{\operatorname{Re}\left[  \left(  \frac{\pi}%
{t}\right)  ^{2iT}\Lambda_{1}\left(  T\right)  \right]  }{2\cosh\left(
T\pi\right)  }+\frac{\sum_{k=0}^{\infty}\frac{\sin\left(  2T\log\left(
\frac{\pi}{t}\left\vert 2k+1\right\vert \right)  \right)  \tan\left(
\frac{t^{2}}{2\pi\left\vert 2k+1\right\vert }\right)  }{2k+1}}{2\sinh\left(
T\pi\right)  } \label{I_T(t)_integral_absEtaGamma_residue_sums_Zeta(1-2iT)}%
\end{equation}
which is valid for all positive real $T>0$ and $t>0$, except for $t\neq$
$\pi\sqrt{\left\vert 2k+1\right\vert \left\vert 2l+1\right\vert }$ (i.e.
avoiding the poles of $\tan\left(  \frac{t^{2}}{2\pi\left\vert 2k+1\right\vert
}\right)  $).

\section{Asymptotic of $\left\vert \eta\left(  \sigma+iT\right)  \right\vert
^{2}$ for large $T$}

\subsection{Splitting $H_{T}\left(  t\right)  $ into two integrals}

\label{sec_splitting_integral_2parts}We split
(\ref{abs_eta(s)Gamma(s)_Mellin_I_T(t)_integral}) into two parts,%
\[
\left\vert \eta\left(  \sigma+iT\right)  \Gamma\left(  \sigma+iT\right)
\right\vert ^{2}=4\int_{0}^{\nu}t^{2\sigma-1}H_{T}\left(  t\right)
dt+4\int_{\nu}^{\infty}t^{2\sigma-1}H_{T}\left(  t\right)  dt
\]
where $\nu$ is a positive real, tunable parameter. If $\nu$ is sufficiently
large, then we introduce the large $t$-asymptotic
(\ref{H_T(t)_very_large_t_asymptotic}) of $H_{T}\left(  t\right)  $,%
\begin{align*}
\int_{\nu}^{\infty}t^{2\sigma-1}H_{T}\left(  t\right)  dt  &  =\frac{\sqrt
{\pi}}{2}\int_{\nu}^{\infty}t^{2\sigma-1-\frac{1}{2}}e^{-2t}\left(  1+O\left(
\frac{1}{t}\right)  \right)  dt\\
&  =\frac{\sqrt{\pi}}{2^{2\sigma+\frac{1}{2}}}\int_{2\nu}^{\infty}%
x^{2\sigma-\frac{3}{2}}e^{-x}\left(  1+O\left(  \frac{1}{x}\right)  \right)
dx\\
&  =\frac{\sqrt{\pi}}{2^{2\sigma+\frac{1}{2}}}\left(  1+O\left(  \frac{1}{\nu
}\right)  \right)  \Gamma\left(  2\sigma-\frac{1}{2},2\nu\right)
\end{align*}
Invoking the asymptotics of the incomplete Gamma integral $\Gamma\left(
a,z\right)  \sim z^{a-1}e^{-z}\left(  1+O\left(  \frac{1}{z}\right)  \right)
$ (see e.g. \cite[eq. (16.21), p. 289]{PVM_Mittag-Leffler_Gamma}) results in
the estimate%
\[
\int_{\nu}^{\infty}t^{2\sigma-1}H_{T}\left(  t\right)  dt=\frac{\sqrt{\pi}}%
{4}\left(  1+O\left(  \frac{1}{\nu}\right)  \right)  \nu^{2\sigma-\frac{3}{2}%
}e^{-2\nu}%
\]
so that (\ref{abs_eta(s)Gamma(s)_Mellin_I_T(t)_integral}) becomes%

\begin{equation}
\left\vert \eta\left(  \sigma+iT\right)  \Gamma\left(  \sigma+iT\right)
\right\vert ^{2}=4\int_{0}^{\nu}t^{2\sigma-1}H_{T}\left(  t\right)
dt+\sqrt{\pi}\left(  1+O\left(  \frac{1}{\nu}\right)  \right)  \nu
^{2\sigma-\frac{3}{2}}e^{-2\nu}
\label{abs_eta(s)Gamma(s)_order_nu_approximation}%
\end{equation}

Since the $k$-series in
(\ref{I_T(t)_integral_absEtaGamma_residue_sums_Zeta(1-2iT)}) is absolutely
convergent, we can reverse the infinite sum and the integration,%
\begin{align}
\int_{0}^{\nu}t^{2\sigma-1}H_{T}\left(  t\right)  dt &  =-\frac{\int_{0}^{\nu
}t^{2\sigma-1}\operatorname{Re}\left[  \left(  \frac{\pi}{t}\right)
^{2iT}\Lambda_{1}\left(  T\right)  \right]  dt}{2\cosh\left(  T\pi\right)
}+\frac{\int_{0}^{\nu}t^{2\sigma-1}\sum_{k=0}^{\infty}\frac{\sin\left(
2T\log\left(  \frac{\pi}{t}\left\vert 2k+1\right\vert \right)  \right)
\tan\left(  \frac{t^{2}}{2\pi\left\vert 2k+1\right\vert }\right)  }{2k+1}%
dt}{2\sinh\left(  T\pi\right)  }\nonumber\\
&  =-\frac{\nu^{2\sigma}\operatorname{Re}\left[  \frac{\left(  \frac{\pi}{\nu
}\right)  ^{2iT}\Lambda_{1}\left(  T\right)  }{\sigma-iT}\right]  }%
{4\cosh\left(  \pi T\right)  }+\frac{\sum_{k=0}^{\infty}\frac{\int_{0}^{\nu
}t^{2\sigma-1}\sin\left(  2T\log\left(  \frac{\pi}{t}\left\vert
2k+1\right\vert \right)  \right)  \tan\left(  \frac{t^{2}}{2\pi\left\vert
2k+1\right\vert }\right)  dt}{2k+1}}{2\sinh\left(  T\pi\right)  }%
\label{int_HT(t)_exact}%
\end{align}
Again, the values $t=\pi\sqrt{\left(  2k+1\right)  \left(  2l+1\right)  }$ for
$k,l\in\mathbb{N}$, corresponding to poles of $\tan\left(  \frac{t^{2}}%
{2\pi\left\vert 2k+1\right\vert }\right)  \rightarrow\infty$,$\ $should be
excluded in the integration of the above tan-integral. Using $\sin
z=\frac{e^{iz}-e^{-iz}}{2i}$, we rewrite the integral in
(\ref{int_HT(t)_exact}) as%
\begin{align*}
I_{T}\left(  \nu\right)   &  =\int_{0}^{\nu}t^{2\sigma-1}\sin\left(
2T\log\left(  \frac{\pi}{t}\left\vert 2k+1\right\vert \right)  \right)
\tan\left(  \frac{t^{2}}{2\pi\left\vert 2k+1\right\vert }\right)  dt\\
&  =\frac{1}{2i}\int_{0}^{\nu}t^{2\sigma-1}\left(  t^{-2iT}\pi^{2iT}\left(
2k+1\right)  ^{2Ti}-t^{2iT}\pi^{-2iT}\left(  2k+1\right)  ^{-2Ti}\right)
\tan\left(  \frac{t^{2}}{2\pi\left\vert 2k+1\right\vert }\right)  dt\\
&  =\operatorname{Im}\left(  \pi^{2iT}\left(  2k+1\right)  ^{2Ti}\int_{0}%
^{\nu}t^{2\sigma-2iT-1}\tan\left(  \frac{t^{2}}{2\pi\left\vert 2k+1\right\vert
}\right)  dt\right)
\end{align*}
After letting $x=\frac{t^{2}}{2\pi\left\vert 2k+1\right\vert }$, we obtain%
\[
I_{T}\left(  \nu\right)  =\operatorname{Im}\left(  2^{\sigma-1-iT}\pi
^{\sigma+iT}\left(  2k+1\right)  ^{\sigma+iT}\int_{0}^{\frac{\nu^{2}}%
{2\pi\left\vert 2k+1\right\vert }}x^{\sigma-iT-1}\tan\left(  x\right)
dx\right)
\]
Rather than using Cauchy principal values, Appendix \ref{sec_TanInt} presents
a contour integral (\ref{TanInt_complex}) for the integral $\int_{0}^{x}%
t^{s}\tan\left(  t\right)  dt$.

The small $\nu$-regime is relatively easy: for $0<\nu<\pi$, $\sigma>0$ and
$T>0$, the series (\ref{Inverse_Mellin_H_T(t)}) can be integrated term-wise
leading to%
\begin{equation}
4\int_{0}^{\nu}t^{2\sigma-1}H_{T}\left(  t\right)  dt=-\frac{\nu^{2\sigma}%
}{\cosh\left(  \pi T\right)  }\operatorname{Re}\left[  \frac{\left(  \frac
{\pi}{\nu}\right)  ^{2iT}\Lambda_{1}\left(  T\right)  }{\sigma-iT}\right]
+\frac{\nu^{2\sigma}}{\sinh\pi T}\sum_{m=1}^{\infty}\operatorname{Im}\left[
\frac{\left(  \frac{\pi}{\nu}\right)  ^{2iT}\Lambda_{2m}\left(  T\right)
}{\sigma+2m-1-iT}\right]  c_{m}\left(  \frac{\nu^{2}}{2\pi}\right)  ^{2m-1}
\label{abs_eta(s)Gamma(s)_small_nu}%
\end{equation}
where $\Lambda_{k}\left(  T\right)  =\left(  1-2^{2iT-k}\right)  \zeta(k-2iT)$
in (\ref{def_Lambda_k}) and $c_{m}$ is the $m$-th Taylor coefficient of
$\tan\left(  z\right)  =\sum_{m=0}^{\infty}c_{m}z^{2m-1}$.

\textbf{In summary}, substituting (\ref{int_HT(t)_exact}) in
(\ref{abs_eta(s)Gamma(s)_order_nu_approximation}) results, for $T>0$ and
$\sigma>0$ and a large, real tunable parameter $\nu>0$ in%
\begin{align}
\left\vert \eta\left(  \sigma+iT\right)  \Gamma\left(  \sigma+iT\right)
\right\vert ^{2}  &  =-\frac{\nu^{2\sigma}\operatorname{Re}\left[
\frac{\left(  \frac{\pi}{\nu}\right)  ^{2iT}\Lambda_{1}\left(  T\right)
}{\sigma-iT}\right]  }{\cosh\left(  \pi T\right)  }+\frac{\operatorname{Im}%
\left(  2^{\sigma-iT}\pi^{\sigma+iT}\sum_{k=0}^{\infty}\frac{\int_{0}%
^{\frac{\nu^{2}}{2\pi\left\vert 2k+1\right\vert }}x^{\sigma-iT-1}\tan\left(
x\right)  dx}{\left(  2k+1\right)  ^{1-\sigma-iT}}\right)  }{\sinh\left(
T\pi\right)  }\nonumber\\
&  \hspace{0.5cm}+\sqrt{\pi}\left(  1+O\left(  \frac{1}{\nu}\right)  \right)
\nu^{2\sigma-\frac{3}{2}}e^{-2\nu}
\label{abs_eta(s)Gamma(s)_asymptotic_parameter_nu_Lambda}%
\end{align}

\subsection{Large $T$ estimate of $\left\vert \eta\left(  \sigma+iT\right)
\right\vert ^{2}$}

\label{sec_Large_T_estimate_abseta}If we choose $\nu=\frac{\pi}{2}T$ in
(\ref{abs_eta(s)Gamma(s)_asymptotic_parameter_nu_Lambda}) and assume that $T$
is large enough, then we arrive at our important relation for $\left\vert
\eta\left(  \sigma+iT\right)  \right\vert ^{2}$, valid for $\sigma>0$ and
large $T$,
\begin{equation}
\left\vert \eta\left(  \sigma+iT\right)  \right\vert ^{2}=-\frac{\left(
\frac{\pi}{2}T\right)  ^{2\sigma}Z_{\sigma}\left(  T\right)  }{\cosh\left(
\pi T\right)  \left\vert \Gamma\left(  \sigma+iT\right)  \right\vert ^{2}%
}+\frac{\left(  2\pi\right)  ^{\sigma}\Phi_{\sigma}\left(  T\right)  }%
{\sinh\left(  T\pi\right)  \left\vert \Gamma\left(  \sigma+iT\right)
\right\vert ^{2}}+R_{\sigma}\left(  T\right)
\label{abs_eta(s+iT)^2_asymptotic_T_Lambda}%
\end{equation}
where%
\begin{equation}
Z_{\sigma}\left(  T\right)  =\operatorname{Re}\left[  \frac{\left(  \frac
{2}{T}\right)  ^{2iT}\Lambda_{1}\left(  T\right)  }{\sigma-iT}\right]
=\operatorname{Re}\left(  \left(  \frac{2}{T}\right)  ^{2iT}\left(
1-2^{2iT-1}\right)  \frac{\zeta(1-2iT)}{\sigma-iT}\right)  \label{def_Zs(T)}%
\end{equation}
and%
\begin{equation}
\Phi_{\sigma}\left(  T\right)  =\operatorname{Im}\left(  \left(  \frac{\pi}%
{2}\right)  ^{iT}\sum_{k=0}^{\infty}\frac{\int_{0}^{\frac{\pi T^{2}%
}{8\left\vert 2k+1\right\vert }}x^{\sigma-iT-1}\tan\left(  x\right)
dx}{\left(  2k+1\right)  ^{1-\sigma-iT}}\right)  \label{def_PHI_series}%
\end{equation}
and where the remainder%
\begin{equation}
R_{\sigma}\left(  T\right)  =\frac{4\int_{\frac{\pi}{2}T}^{\infty}%
t^{2\sigma-1}H_{T}\left(  t\right)  dt}{\left\vert \Gamma\left(
\sigma+iT\right)  \right\vert ^{2}}=\sqrt{\pi}\left(  1+O\left(  \frac{1}%
{T}\right)  \right)  \frac{\left(  \frac{\pi}{2}T\right)  ^{2\sigma-\frac
{3}{2}}e^{-T\pi}}{\left\vert \Gamma\left(  \sigma+iT\right)  \right\vert ^{2}}
\label{def_Remainder_Rs(T)}%
\end{equation}

The right-hand side of remainder $R_{\sigma}\left(  T\right)  $ in
(\ref{def_Remainder_Rs(T)}) is not exactly known in $\sigma$ and $T$, but is
only a large $T$ estimate, which confines the sequel to an asymptotic
analysis. The asymptotic of the Gamma function $\left\vert \Gamma\left(
\sigma+iT\right)  \right\vert ^{2}=2\pi T^{2\sigma-1}e^{-\pi T}\left(
1+O\left(  \frac{1}{T}\right)  \right)  $ in \cite[eq. (14.8) on p.
252]{PVM_Mittag-Leffler_Gamma}, valid for large $T$ and fixed $\sigma$,
perfectly cancels the exponential factor $e^{-T\pi}$ in the remainder
(\ref{def_Remainder_Rs(T)})%
\[
R_{\sigma}\left(  T\right)  =\pi^{2\sigma-2}2^{-2\sigma+\frac{1}{2}}%
T^{-\frac{1}{2}}\left(  1+O\left(  \frac{1}{T}\right)  \right)
\]
Similarly, with%
\[
\left\{
\begin{array}
[c]{c}%
\cosh\left(  \pi T\right)  \left\vert \Gamma\left(  \sigma+iT\right)
\right\vert ^{2}=\pi T^{2\sigma-1}\left(  1+e^{-2\pi T}\right)  \left(
1+O\left(  \frac{1}{T}\right)  \right)  =\pi T^{2\sigma-1}\left(  1+O\left(
\frac{1}{T}\right)  \right)  \\
\sinh\left(  T\pi\right)  \left\vert \Gamma\left(  \sigma+iT\right)
\right\vert ^{2}=\pi T^{2\sigma-1}\left(  1-e^{-2\pi T}\right)  \left(
1+O\left(  \frac{1}{T}\right)  \right)  =\pi T^{2\sigma-1}\left(  1+O\left(
\frac{1}{T}\right)  \right)
\end{array}
\right.
\]
the asymptotic of (\ref{abs_eta(s+iT)^2_asymptotic_T_Lambda}), for large $T$
and fixed $\sigma>0$, is%
\begin{equation}
\left\vert \eta\left(  \sigma+iT\right)  \right\vert ^{2}=\left(  1+O\left(
\frac{1}{T}\right)  \right)  \pi^{2\sigma-1}2^{-2\sigma}\left(  -TZ_{\sigma
}\left(  T\right)  +2^{3\sigma}\frac{T^{1-2\sigma}}{\pi^{\sigma}}\Phi_{\sigma
}\left(  T\right)  +\frac{1}{\pi}\sqrt{\frac{2}{T}}\right)
\label{abs_eta(s+iT)^2_dominant_order_large_T}%
\end{equation}
The definition (\ref{def_Zs(T)}) and the order estimate\footnote{Sharper order
estimates exist \cite[Chapter 6]{Titchmarshzeta}, for example, the Weyl-van
der Corput estimate $\zeta\left(  1+iT\right)  =O\left(  \left(  \log
T\log(\log T)\right)  ^{\frac{3}{4}}\right)  $.} $\zeta(1-2iT)=\log T$ in
\cite[Theorem 3.5]{Titchmarshfunctions} show that%
\[
TZ_{\sigma}\left(  T\right)  =\operatorname{Re}\left(  \left(  \frac{2}%
{T}\right)  ^{2iT}\left(  1-2^{2iT-1}\right)  \frac{\zeta(1-2iT)}{\frac
{\sigma}{T}-i}\right)  =O\left(  T^{\varepsilon}\right)
\]
with arbitrarily small real $\varepsilon>0$. Hence, $T^{\varepsilon}$ is the
\textquotedblleft best polynomial in $T$\textquotedblright, with lowest
possible exponent $\varepsilon$,\ that upper bounds $\log T$ most tightly. The
large $T$ order of $TZ_{\sigma}\left(  T\right)  $ does not depend upon
$\sigma$.

\textbf{In summary}, for large $T$ and a fixed $\sigma>0$, we find from
(\ref{abs_eta(s+iT)^2_dominant_order_large_T}) that%
\begin{equation}
\left\vert \eta\left(  \sigma+iT\right)  \right\vert ^{2}=\left(  1+O\left(
\frac{1}{T}\right)  \right)  \left(  2^{\sigma}\pi^{\sigma-1}T^{1-2\sigma}%
\Phi_{\sigma}\left(  T\right)  +O\left(  T^{\varepsilon}\right)  \right)
\label{abs_eta(s+iT)^2_rough_order_estimate}%
\end{equation}

Since each term in (\ref{abs_eta(s+iT)^2_asymptotic_T_Lambda}) has been
considered independently, the order estimate
(\ref{abs_eta(s+iT)^2_rough_order_estimate}) neglects possible cancellation
between $-\pi^{2\sigma-1}2^{-2\sigma}TZ_{\sigma}\left(  T\right)  +2^{\sigma
}\pi^{\sigma-1}T^{1-2\sigma}\Phi_{\sigma}\left(  T\right)  $, so that the best
possible \textquotedblleft polynomial in $T$\textquotedblright\ of $\left\vert
\eta\left(  \sigma+iT\right)  \right\vert ^{2}$ may be sharper than
(\ref{abs_eta(s+iT)^2_rough_order_estimate}). The fact that $\left\vert
\eta\left(  \sigma+iT\right)  \right\vert ^{2}=1+O\left(  1\right)  $ for
$\sigma>1$ (as follows from the Dirichlet series
(\ref{Dirichlet_series_Eta_function})) illustrates that cancellation must
occur. However, if we can show that $\left\vert \eta\left(  \sigma+iT\right)
\right\vert ^{2}=O\left(  T^{\varepsilon}\right)  $ for $\sigma>\frac{1}{2}$,
then LH is demonstrated. Therefore, we confine the sequel analysis to the
critical strip $0<\sigma<1$. It remains to determine the lowest possible
\textquotedblleft polynomial exponent $a\left(  \sigma\right)  $ in
$T$\textquotedblright\ of $\Phi_{\sigma}\left(  T\right)  =O\left(
T^{a\left(  \sigma\right)  }\right)  $ in (\ref{def_PHI_series}).

\subsection{The order of the sum $\Phi_{\sigma}\left(  T\right)  $ in
(\ref{def_PHI_series}) for large $T$ and fixed $\sigma>0$}

\label{sec_order_PHI_largeT}

\subsubsection{Application of functional equation
(\ref{func_eq_abs_eta^2_largeT}) of $\left\vert \eta\left(  1-\sigma
+iT\right)  \right\vert ^{2}$ for large $T$ and fixed $\sigma>0$}

\label{sec_func_eq_square_eta}So far, we have not yet used the functional
equation (\ref{func_eq_eta_explicit}) of the Eta-function, which is
(\ref{func_eq_abs_eta^2_largeT})
\[
\left\vert \eta\left(  1-\sigma+iT\right)  \right\vert ^{2}=\left(
2\pi\right)  ^{1-2\sigma}C\left(  \sigma\right)  T^{2\sigma-1}\left(
1+O\left(  \frac{1}{T}\right)  \right)  \;\left\vert \eta\left(
\sigma+iT\right)  \right\vert ^{2}%
\]
for large $T$. Introducing (\ref{abs_eta(s+iT)^2_rough_order_estimate}) at the
\emph{right-hand side} of the functional equation
(\ref{func_eq_abs_eta^2_largeT}) yields%
\begin{align*}
\left\vert \eta\left(  1-\sigma+iT\right)  \right\vert ^{2} &  =\left(
2\pi\right)  ^{1-2\sigma}C\left(  \sigma\right)  T^{2\sigma-1}\left(
2^{\sigma}\pi^{\sigma-1}T^{1-2\sigma}\Phi_{\sigma}\left(  T\right)  +O\left(
T^{\varepsilon}\right)  \right)  \left(  1+O\left(  \frac{1}{T}\right)
\right)  \\
&  =\left(  2^{1-\sigma}\pi^{-\sigma}C\left(  \sigma\right)  \Phi_{\sigma
}\left(  T\right)  +O\left(  T^{2\sigma-1+\varepsilon}\right)  \right)
\left(  1+O\left(  \frac{1}{T}\right)  \right)
\end{align*}
Substituting (\ref{abs_eta(s+iT)^2_rough_order_estimate}) in the
\emph{left-hand side} of (\ref{func_eq_abs_eta^2_largeT}) gives%
\[
\left\vert \eta\left(  1-\sigma+iT\right)  \right\vert ^{2}=\left(  1+O\left(
\frac{1}{T}\right)  \right)  \left(  2^{1-\sigma}\pi^{-\sigma}T^{2\sigma
-1}\Phi_{1-\sigma}\left(  T\right)  +O\left(  T^{\varepsilon}\right)  \right)
\]
Equating left- and right-hand sides of the functional equation
(\ref{func_eq_abs_eta^2_largeT}), up to the largest order terms (i.e. omitting
the factor $\left(  1+O\left(  \frac{1}{T}\right)  \right)  $), yields
\[
2^{1-\sigma}\pi^{-\sigma}C\left(  \sigma\right)  \Phi_{\sigma}\left(
T\right)  +O\left(  T^{2\sigma-1+\varepsilon}\right)  =2^{1-\sigma}%
\pi^{-\sigma}T^{2\sigma-1}\Phi_{1-\sigma}\left(  T\right)  +O\left(
T^{\varepsilon}\right)
\]

If $\Phi_{\sigma}\left(  T\right)  =O\left(  T^{a\left(  \sigma\right)
}\right)  $, where the unknown, real function $a\left(  \sigma\right)  $ is
the lowest possible polynomial exponent of $T$ (similar to Footnote 3), then
the functional equation implies that%
\begin{equation}
O\left(  T^{a\left(  \sigma\right)  }\right)  =O\left(  T^{a\left(
1-\sigma\right)  +2\sigma-1}\right)  +O\left(  T^{\varepsilon}\right)
+O\left(  T^{\varepsilon+2\sigma-1}\right)  \label{order_PHI_funct_eq}%
\end{equation}
where the real number $\varepsilon>0$ can be made arbitrarily small. There are
two regimes, $\sigma<\frac{1}{2}$ and $\sigma>\frac{1}{2}$.

(i) If $\sigma\geq\frac{1}{2}$, then (\ref{order_PHI_funct_eq}) indicates that%
\[
O\left(  T^{a\left(  \sigma\right)  }\right)  =O\left(  T^{a\left(
1-\sigma\right)  +2\sigma-1}\right)  +O\left(  T^{\varepsilon+2\sigma
-1}\right)
\]
which is, for the smallest possible order exponents, equivalent\footnote{The
inequality sign is due to possible cancellation of the terms at the right-hand
side, whose individual order estimate is given.} to%
\[
a\left(  \sigma\right)  \leq\max\left(  a\left(  1-\sigma\right)
+2\sigma-1,\varepsilon+2\sigma-1\right)
\]
which implies that%
\[
\left\{
\begin{array}
[c]{lc}%
a\left(  \sigma\right)  \leq a\left(  1-\sigma\right)  +2\sigma-1 & \text{if
}a\left(  1-\sigma\right)  >\varepsilon\\
a\left(  \sigma\right)  \leq\varepsilon+2\sigma-1 & \text{if }a\left(
1-\sigma\right)  \leq\varepsilon
\end{array}
\right.
\]
The first case, where $a\left(  1-\sigma\right)  >\varepsilon$, means that
there exist a real number $\varepsilon_{D}>0$, so that $a\left(
1-\sigma\right)  =\varepsilon+\varepsilon_{D}$. Hence, there holds that
$a\left(  \sigma\right)  \leq\varepsilon+2\sigma-1+\varepsilon_{D}$, which is
less sharp an upper bound than the second case $a\left(  \sigma\right)
\leq\varepsilon+2\sigma-1$. Since $a\left(  \sigma\right)  $ is the lowest
possible exponent, we conclude that the last case with tighter bound holds.

(ii) If $\sigma<\frac{1}{2}$, then (\ref{order_PHI_funct_eq}) becomes%
\[
O\left(  T^{a\left(  \sigma\right)  }\right)  =O\left(  T^{a\left(
1-\sigma\right)  +2\sigma-1}\right)  +O\left(  T^{\varepsilon}\right)
\]
which is equivalent to%
\[
a\left(  \sigma\right)  \leq\max\left(  a\left(  1-\sigma\right)
+2\sigma-1,\varepsilon\right)
\]
which implies that%
\[
\left\{
\begin{array}
[c]{lc}%
a\left(  \sigma\right)  \leq a\left(  1-\sigma\right)  +2\sigma-1 & \text{if
}a\left(  1-\sigma\right)  +2\sigma-1>\varepsilon\\
a\left(  \sigma\right)  \leq\varepsilon & \text{if }a\left(  1-\sigma\right)
+2\sigma-1\leq\varepsilon
\end{array}
\right.
\]
By a similar reasoning as in regime (i), only the last case holds:
\textquotedblleft if $a\left(  1-\sigma\right)  \leq\varepsilon+1-2\sigma$,
then $a\left(  \sigma\right)  \leq\varepsilon$\textquotedblright. After
replacing $\sigma$ by $1-\sigma$, we arrive at, \textquotedblleft if $a\left(
\sigma\right)  \leq\varepsilon+2\sigma-1$, then $a\left(  1-\sigma\right)
\leq\varepsilon$\textquotedblright. The correct case in regime (i) is:
\textquotedblleft if $a\left(  1-\sigma\right)  \leq\varepsilon$, then
$a\left(  \sigma\right)  \leq\varepsilon+2\sigma-1$\textquotedblright. Both
implications in regime (i) and regime (ii) are only compatible if the equality
sign holds.

\textbf{In summary}, the functional equation (\ref{func_eq_abs_eta^2_largeT})
indicates, for large $T$ and fixed $\sigma$, that%
\begin{equation}
\left\{
\begin{array}
[c]{lc}%
\Phi_{\sigma}\left(  T\right)  =O\left(  T^{\varepsilon+2\sigma-1}\right)  &
\text{if }\sigma\geq\frac{1}{2}\\
\Phi_{\sigma}\left(  T\right)  =O\left(  T^{\varepsilon}\right)  & \text{if
}\sigma<\frac{1}{2}%
\end{array}
\right.  \label{order_PHI_funct_eq_final}%
\end{equation}

\subsection{Summary}

The \emph{highest} possible order of $\Phi_{\sigma}\left(  T\right)  =O\left(
T^{\varepsilon+2\sigma-1}\right)  $ for $\sigma>0$ is directly and
independently of the functional equation computed from (\ref{def_PHI_series})
in Appendix \ref{sec_computation_order_PHI} and agrees with
(\ref{order_PHI_funct_eq_final}) for $\sigma\geq\frac{1}{2}$. The order
estimate (\ref{order_PHI_funct_eq_final}) of $\Phi_{\sigma}\left(  T\right)  $
and the order estimate (\ref{abs_eta(s+iT)^2_rough_order_estimate}) of
$\left\vert \eta\left(  \sigma+iT\right)  \right\vert ^{2}$ are in line with LH.

Since our computations towards a verification of LH \emph{only use classical
complex function theory}, we question whether also RH can be proved only with
classical complex function theory.

\vspace{1cm}

\medskip\textbf{Acknowledgements} I am very grateful to Christoph Pieck for
his comments on the first version of 5 December. In particular, he showed me
the equality in (\ref{Zeta(1-2iT)_divergent_series}) and he gave
(\ref{abs_eta(s)Gamma(s)_small_nu}).

\textbf{Version update v2}: Compared to version 1, Section
\ref{sec_small_t_HT(t)} is improved, due to Christoph Pieck. Appendices
\ref{sec_inverse_Mellin_transform} and \ref{sec_TanInt} are added as well as
Section \ref{sec_order_PHI_largeT}, whereas Section 4.2 in version 1, that
invoked the functional equation, is removed.

\textbf{Version update v3} is a serious rewriting of version v2.

{\footnotesize
\bibliographystyle{plain}
\bibliography{cac,math,misc,net,pvm,qth,tel}
}

\appendix{}

\section{Computation of $H_{T}\left(  t\right)  $ by inverse Mellin transform}

\label{sec_inverse_Mellin_transform}

\subsection{Series for $H_{T}\left(  t\right)  $ and small real $t$}

Christoph Pieck informed me\footnote{Email on 23 December 2026.} that the
scope of $\sigma$ in (\ref{abs_eta(s)Gamma(s)_Mellin_I_T(t)_integral}) can be
extended to complex $z$ with $\operatorname{Re}\left(  z\right)  >0$, yielding%
\begin{equation}
\eta\left(  z+iT\right)  \eta\left(  z-iT\right)  \Gamma\left(  z+iT\right)
\Gamma\left(  z-iT\right)  =4\int_{0}^{\infty}t^{2z-1}H_{T}\left(  t\right)
dt \label{Mellin_H_T(t)_Christoph_Pieck}%
\end{equation}
After letting $u=t^{2}$, we obtain the Mellin transform%
\[
\int_{0}^{\infty}u^{z-1}H_{T}\left(  \sqrt{u}\right)  du=\frac{1}{2}%
\eta\left(  z+iT\right)  \eta\left(  z-iT\right)  \Gamma\left(  z+iT\right)
\Gamma\left(  z-iT\right)
\]
whose inverse is, with $c>0$,%
\begin{equation}
H_{T}\left(  \sqrt{u}\right)  =\frac{1}{4\pi i}\int_{c-i\infty}^{c+i\infty
}\eta\left(  z+iT\right)  \eta\left(  z-iT\right)  \Gamma\left(  z+iT\right)
\Gamma\left(  z-iT\right)  u^{-z}dz \label{Inverse_Mellin_H_T(t)}%
\end{equation}
The functional equation (\ref{func_eq_eta_explicit})
\[
\Gamma(-s)\;\eta(-s)=\frac{\left(  1-2^{s+1}\right)  \pi\eta(s+1)}{\left(
1-2^{-s}\right)  \left(  2\pi\right)  ^{s+1}\cos\frac{\pi}{2}\left(  s\right)
}\,=-\frac{\left(  1-2^{-\left(  s+1\right)  }\right)  \pi\zeta(s+1)}%
{\pi^{s+1}\cos\frac{\pi}{2}\left(  s\right)  }\,
\]
indicates that $\lim_{s\rightarrow\infty}\Gamma(-z)\;\eta(-z)u^{z}=0$,
provided that $0<u<\pi$. Hence, we can close the contour in
(\ref{Inverse_Mellin_H_T(t)}) over the negative $\operatorname{Re}\left(
s\right)  $-plane, where we encounter simple poles at the zeros of $\cos
\frac{\pi}{2}\left(  z\pm iT\right)  =0$, i.e. $z=1-2m\mp iT$ for integer
$m\geq1$ and at the simple pole of $\zeta(z\pm iT+1)$ at $z\pm iT+1=1$, i.e.
$s=\mp iT$. By Cauchy's residue theorem, (\ref{Inverse_Mellin_H_T(t)}) equals
the residue sums%
\begin{align*}
H_{T}\left(  \sqrt{u}\right)   &  =\frac{1}{2}\sum_{m=1}^{\infty}%
\lim_{z\rightarrow1-2m+iT}\left(  \eta\left(  z+iT\right)  \Gamma\left(
z+iT\right)  \eta\left(  z-iT\right)  \Gamma\left(  z-iT\right)  u^{-z}\left(
z-1+2m+iT\right)  \right) \\
&  +\frac{1}{2}\sum_{m=1}^{\infty}\lim_{z\rightarrow1-2m-iT}\left(
\eta\left(  z+iT\right)  \Gamma\left(  z+iT\right)  \left(  z-1+2m-iT\right)
\eta\left(  z-iT\right)  \Gamma\left(  z-iT\right)  u^{-z}\right) \\
&  +\lim_{z\rightarrow iT}\frac{1}{2}\eta\left(  z+iT\right)  \Gamma\left(
z+iT\right)  \eta\left(  z-iT\right)  \Gamma\left(  z-iT\right)  \left(
z-iT\right)  u^{-z}\\
&  +\lim_{s\rightarrow-iT}\frac{1}{2}\eta\left(  z+iT\right)  \Gamma\left(
z+iT\right)  \left(  z+iT\right)  \eta\left(  z-iT\right)  \Gamma\left(
z-iT\right)  u^{-z}%
\end{align*}

The first limit, is, with $\Gamma(w)\eta(w)\,=\frac{\left(  1-2^{-w+1}\right)
\pi\zeta(-w+1)}{\left(  2\pi\right)  ^{-w+1}\cos\frac{\pi}{2}\left(  w\right)
}$,%
\begin{align*}
L_{1} &  =\lim_{z\rightarrow1-2m+iT}\left(  \eta\left(  z+iT\right)
\Gamma\left(  z+iT\right)  u^{-z}\eta\left(  z-iT\right)  \Gamma\left(
z-iT\right)  \left(  z-1+2m+iT\right)  \right)  \\
&  =\eta\left(  1-2m+2iT\right)  \Gamma\left(  1-2m+2iT\right)  u^{-1+2m-iT}%
\lim_{z\rightarrow1-2m+iT}\frac{\left(  1-2^{-z+iT+1}\right)  \pi
\zeta(-z+iT+1)}{\left(  2\pi\right)  ^{-z+iT+1}}\frac{\left(
z-1+2m+iT\right)  }{\cos\frac{\pi}{2}\left(  z-iT\right)  }%
\end{align*}
After invoking the de l'Hospital's rule,%
\begin{align*}
\lim_{z\rightarrow1-2m+iT}\frac{\left(  z-1+2m+iT\right)  }{\cos\frac{\pi}%
{2}\left(  z-iT\right)  } &  =\lim_{z\rightarrow1-2m+iT}\frac{1}{-\frac{\pi
}{2}\sin\frac{\pi}{2}\left(  z-iT\right)  }=\frac{1}{-\frac{\pi}{2}\sin
\frac{\pi}{2}\left(  1-2m\right)  }\\
&  =\frac{2}{\pi}\left(  -1\right)  ^{m-1}%
\end{align*}
we find that%
\begin{align*}
L_{1} &  =\frac{2}{\pi}\left(  -1\right)  ^{m-1}\frac{\left(  1-2^{2m-2iT}%
\right)  \pi\zeta(2m-2iT)}{\left(  2\pi\right)  ^{2m-2iT}\cos\frac{\pi}%
{2}\left(  1-2m+2iT\right)  }u^{-iT}\frac{\left(  1-2^{2m}\right)  \pi
\zeta(2m)}{\left(  2\pi\right)  ^{2m}}u^{2m-1}\\
&  =\left(  -1\right)  ^{m-1}\frac{\left(  2\pi\right)  ^{2iT}\left(
1-2^{2m-2iT}\right)  \zeta(2m-2iT)}{\cos\frac{\pi}{2}\left(  1-2m+2iT\right)
}u^{-iT}\frac{\left(  1-2^{2m}\right)  \zeta(2m)}{\left(  2\pi\right)  ^{2m}%
}\left(  \frac{u}{2\pi}\right)  ^{2m-1}%
\end{align*}
With%
\begin{align*}
\cos\frac{\pi}{2}\left(  1-2m+2iT\right)   &  =\cos\frac{\pi}{2}\left(
1-2m\right)  \cos\frac{\pi}{2}\left(  2iT\right)  -\sin\frac{\pi}{2}\left(
1-2m\right)  \sin\frac{\pi}{2}\left(  2iT\right)  \\
&  =i\sin\frac{\pi}{2}\left(  2m-1\right)  \sinh\pi T=i\left(  -1\right)
^{m}\sinh\pi T
\end{align*}
and the Taylor series around $z_{0}=0$,%
\begin{equation}
\tan\left(  z\right)  =\sum_{m=1}^{\infty}c_{m}z^{2m-1}%
\label{Taylor_series_tan(x)}%
\end{equation}
with $m$-th Taylor coefficient $c_{m}=2\left(  2^{2m}-1\right)  \frac
{\zeta\left(  2m\right)  }{\pi^{2m}}$, the first residue sum is%
\[
L_{1}=i\left(  \frac{2\pi}{\sqrt{u}}\right)  ^{2iT}\frac{\left(
1-2^{2m-2iT}\right)  \zeta(2m-2iT)}{\sinh\pi T}\left(  1-2^{2m}\right)
\frac{\zeta(2m)}{\left(  2\pi\right)  ^{2m}}\left(  \frac{u}{\left(
2\pi\right)  }\right)  ^{2m-1}%
\]
which is reworked as%
\[
L_{1}=-i\frac{\left(  \frac{\pi}{\sqrt{u}}\right)  ^{2iT}\left(
1-2^{2iT-2m}\right)  \zeta(2m-2iT)}{\sinh\pi T}\frac{c_{m}}{2}\left(  \frac
{u}{2\pi}\right)  ^{2m-1}%
\]
The second limit $L_{2}$ is equal to the complex jugate of $L_{1}$. The third
limit is%
\begin{align*}
L_{3} &  =\lim_{z\rightarrow iT}\frac{1}{2}\eta\left(  z+iT\right)
\Gamma\left(  z+iT\right)  \eta\left(  z-iT\right)  \Gamma\left(  z-iT\right)
\left(  z-iT\right)  u^{-z}\\
&  =\frac{1}{2}\eta\left(  2iT\right)  \Gamma\left(  2iT\right)  \eta\left(
0\right)  \Gamma\left(  1\right)  u^{-iT}=\frac{1}{4}\eta\left(  2iT\right)
\Gamma\left(  2iT\right)  u^{-iT}\\
&  =\frac{\pi}{4}\frac{\left(  1-2^{1-2iT}\right)  \zeta(1-2iT)}{\left(
2\pi\right)  ^{-2iT+1}\cos\left(  i\pi T\right)  }u^{-iT}=\frac{1}{4}%
\frac{2^{-1+2iT}\left(  1-2^{1-2iT}\right)  \zeta(1-2iT)}{\cosh\left(  \pi
T\right)  }\left(  \frac{\pi}{\sqrt{u}}\right)  ^{2iT}%
\end{align*}
and%
\[
L_{3}=-\frac{1}{4}\frac{\left(  \frac{\pi}{\sqrt{u}}\right)  ^{2iT}\left(
1-2^{-1+2iT}\right)  \zeta(1-2iT)}{\cosh\left(  \pi T\right)  }%
\]
Since the fourth limit is also the complex conjugate of $L_{3}$, we arrive at%
\begin{align*}
H_{T}\left(  \sqrt{u}\right)   &  =-\frac{1}{4}\frac{\left(  \frac{\pi}%
{\sqrt{u}}\right)  ^{2iT}\left(  1-2^{-1+2iT}\right)  \zeta(1-2iT)}%
{\cosh\left(  \pi T\right)  }-\frac{1}{4}\frac{\left(  \frac{\pi}{\sqrt{u}%
}\right)  ^{-2iT}\left(  1-2^{-1-2iT}\right)  \zeta(1+2iT)}{\cosh\left(  \pi
T\right)  }\\
&  +\frac{1}{2i}\sum_{m=1}^{\infty}\left(
\begin{array}
[c]{c}%
\frac{\left(  \frac{\pi}{\sqrt{u}}\right)  ^{2iT}\left(  1-2^{2iT-2m}\right)
\zeta(2m-2iT)}{\sinh\pi T}\\
-\frac{\left(  \frac{\pi}{\sqrt{u}}\right)  ^{-2iT}\left(  1-2^{-2iT-2m}%
\right)  \zeta(2m+2iT)}{\sinh\pi T}%
\end{array}
\frac{c_{m}}{2}\left(  \frac{u}{2\pi}\right)  ^{2m-1}\right)
\end{align*}
Finally, replacing $u$ by $t^{2}$ results in the series
(\ref{Taylor_almost_expansion_H_T(t)}), convergent for $0<t<\pi$ and for $T>0$,%

\begin{align*}
H_{T}\left(  t\right)   &  =-\frac{\operatorname{Re}\left[  \left(  \frac{\pi
}{t}\right)  ^{2iT}\left(  1-2^{-1+2iT}\right)  \zeta(1-2iT)\right]  }%
{2\cosh\left(  \pi T\right)  }\\
&  +\frac{1}{2\sinh\pi T}\sum_{m=1}^{\infty}\left(  \operatorname{Im}\left[
\left(  \frac{\pi}{t}\right)  ^{2iT}\left(  1-2^{2iT-2m}\right)
\zeta(2m-2iT)\right]  c_{m}\left(  \frac{t^{2}}{2\pi}\right)  ^{2m-1}\right)
\end{align*}
If $T=0$, then the inverse Mellin-transform (\ref{Inverse_Mellin_H_T(t)}) for
$H_{0}\left(  \sqrt{u}\right)  $ contains double poles at $z\rightarrow1-2m$,
and at $z=0$, with residue, by Cauchy's integral theorem,%
\begin{align*}
H_{0}\left(  \sqrt{u}\right)   &  =\frac{1}{4\pi i}\int_{c-i\infty}%
^{c+i\infty}\frac{\left(  \eta\left(  z\right)  \Gamma\left(  z\right)
\left(  z-2m+1\right)  \right)  ^{2}}{\left(  z-2m+1\right)  ^{2}}dz\\
&  =\frac{1}{2}\left.  \frac{d}{dz}\left\{  u^{-z}\left(  \eta\left(
z\right)  \Gamma\left(  z\right)  \left(  z-2m+1\right)  \right)
^{2}\right\}  \right\vert _{z=0}+\sum_{m=1}^{\infty}\lim_{z\rightarrow
1-2m}\frac{d}{dz}\left\{  u^{-z}\left(  \eta\left(  z\right)  \Gamma\left(
z\right)  \left(  z-2m+1\right)  \right)  ^{2}\right\}
\end{align*}
The derivative $\frac{d}{dz}u^{-z}=-u^{-z}\log u$ illustrates the appearance
of $\log u$ terms, which do not exist in the expansion
(\ref{Taylor_almost_expansion_H_T(t)}) of $H_{T}\left(  t\right)  $ for $T>0$.
We content ourselves to copy the residue computation
(\ref{Taylor_almost_expansion_H_0(t)}), akin to \cite[Appendix A]%
{PVM_Binet_convergentseries}, from Christoph Pieck,%
\[
H_{0}\left(  t\right)  =\frac{1}{4}\log\left(  \frac{\pi}{2t}\right)
-\frac{\gamma}{4}+\frac{1}{\pi}\sum_{m=1}^{\infty}c_{m}\left(  \frac{t^{2}%
}{2\pi}\right)  ^{2m-1}\left\{
\begin{array}
[c]{c}%
\log\left(  \frac{\pi}{t}\right)  \left(  1-2^{2m}\right)  \zeta(2m)\\
-2^{-2m}\left(  \log2\right)  \zeta(2m)-\left(  1-2^{2m}\right)  \zeta
^{\prime}(2m)
\end{array}
\right\}
\]

\subsection{Comparing the two series (\ref{Taylor_almost_expansion_H_T(t)})
and (\ref{I_T(t)_integral_absEtaGamma_residue_sums}) for $H_{T}\left(
t\right)  $}

\label{sec_sin_tan_k_series_HT(t)}

The last series in (\ref{I_T(t)_integral_absEtaGamma_residue_sums}) converges
absolutely. Indeed, for any integer $A\geq0$,%
\[
\left\vert \sum_{k=A}^{\infty}\frac{\sin\left(  2T\log\left(  \frac{\pi}%
{t}\left\vert 2k+1\right\vert \right)  \right)  \tan\left(  \frac{t^{2}}%
{2\pi\left\vert 2k+1\right\vert }\right)  }{2k+1}\right\vert \leq\sum
_{k=A}^{\infty}\frac{\left\vert \tan\left(  \frac{t^{2}}{2\pi\left\vert
2k+1\right\vert }\right)  \right\vert }{2k+1}%
\]
If $\frac{t^{2}}{2\pi\left(  2k+1\right)  }<\frac{\pi}{2}$ or, equivalently,
$\frac{1}{2}\left\lfloor \left(  \frac{t}{\pi}\right)  ^{2}-1\right\rfloor
<k$, then the Taylor series (\ref{Taylor_series_tan(x)}) of $\tan\left(
x\right)  $ shows that $\left\vert \tan\left(  \frac{t^{2}}{2\pi\left\vert
2k+1\right\vert }\right)  \right\vert =\tan\left(  \frac{t^{2}}{2\pi\left\vert
2k+1\right\vert }\right)  =\frac{t^{2}}{2\pi\left\vert 2k+1\right\vert
}+O\left(  \left(  \frac{t^{2}}{2\pi\left\vert 2k+1\right\vert }\right)
^{3}\right)  $. Hence, for $A>\frac{1}{2}\left\lfloor \left(  \frac{t}{\pi
}\right)  ^{2}-1\right\rfloor $, we find, with $\zeta\left(  2\right)
=\sum_{k=1}^{\infty}\frac{1}{k^{2}}=\frac{\pi^{2}}{6}$ that%
\[
\sum_{k=A}^{\infty}\frac{\left\vert \tan\left(  \frac{t^{2}}{2\pi\left\vert
2k+1\right\vert }\right)  \right\vert }{2k+1}<\frac{t^{2}}{2\pi}\sum
_{k=A}^{\infty}\frac{1}{\left(  2k+1\right)  ^{2}}<\frac{t^{2}}{2\pi}\frac
{\pi^{2}}{6}=\frac{t^{2}}{12}%
\]

We can be more precise. If $A>\frac{1}{2}\left\lfloor \left(  \frac{t}{\pi
}\right)  ^{2}-1\right\rfloor $, then we introduce the Taylor series
(\ref{Taylor_serires_tan(x)}) of $\tan\left(  z\right)  =\sum_{m=1}^{\infty
}c_{m}z^{2m-1}$ with Taylor coefficients $c_{m}=2\left(  2^{2m}-1\right)
\frac{\zeta\left(  2m\right)  }{\pi^{2m}}$ into
\[
\Psi_{T}\left(  t;A\right)  =\sum_{k=A}^{\infty}\frac{\sin\left(
2T\log\left(  \frac{\pi}{t}\left\vert 2k+1\right\vert \right)  \right)
\tan\left(  \frac{t^{2}}{2\pi\left\vert 2k+1\right\vert }\right)  }{2k+1}%
\]
yielding%
\[
\Psi_{T}\left(  t;A\right)  =\sum_{k=A}^{\infty}\frac{\sin\left(
2T\log\left(  \frac{\pi}{t}\left\vert 2k+1\right\vert \right)  \right)
}{2k+1}\sum_{m=1}^{\infty}c_{m}\left(  \frac{t^{2}}{2\pi\left\vert
2k+1\right\vert }\right)  ^{2m-1}%
\]
Any Taylor series can be integrated and differentiated within its region of
convergence. Reversing the summations yields%
\[
\Psi_{T}\left(  t;A\right)  =\sum_{m=1}^{\infty}c_{m}\left(  \frac{t^{2}}%
{2\pi}\right)  ^{2m-1}\sum_{k=A}^{\infty}\frac{\sin\left(  2T\log\left(
\frac{\pi}{t}\left\vert 2k+1\right\vert \right)  \right)  }{\left(
2k+1\right)  ^{2m}}%
\]
The $k$-series can be rewritten, with $\sin\left(  2T\log\left(  \frac{\pi}%
{t}\left\vert 2k+1\right\vert \right)  \right)  =\operatorname{Im}\left[
e^{i2T\log\left(  \frac{\pi}{t}\left\vert 2k+1\right\vert \right)  }\right]
=\operatorname{Im}\left[  \left(  \frac{\pi}{t}\left\vert 2k+1\right\vert
\right)  ^{2Ti}\right]  $ as%
\[
\sum_{k=A}^{\infty}\frac{\sin\left(  2T\log\left(  \frac{\pi}{t}\left\vert
2k+1\right\vert \right)  \right)  }{\left(  2k+1\right)  ^{2m}}%
=\operatorname{Im}\left[  \left(  \frac{\pi}{t}\right)  ^{2Ti}\sum
_{k=A}^{\infty}\frac{1}{\left(  2k+1\right)  ^{2m-2Ti}}\right]
\]
As shown in Appendix \ref{sec_functiona_eq_Eta_function}, $\sum_{k=0}^{\infty
}\frac{1}{\left(  2k+1\right)  ^{z}}=\left(  1-2^{-z}\right)  \zeta\left(
z\right)  $. Then, the case $A=0$, where $A>\frac{1}{2}\left\lfloor \left(
\frac{t}{\pi}\right)  ^{2}-1\right\rfloor $, corresponds to $\left(  \frac
{t}{\pi}\right)  ^{2}<1$ and we find the absolutely convergent series for
$m\geq1$
\[
\sum_{k=0}^{\infty}\frac{\sin\left(  2T\log\left(  \frac{\pi}{t}\left\vert
2k+1\right\vert \right)  \right)  }{\left(  2k+1\right)  ^{2m}}%
=\operatorname{Im}\left[  \left(  \frac{\pi}{t}\right)  ^{2Ti}\left(
1-2^{2Ti-2m}\right)  \zeta\left(  2m-2Ti\right)  \right]
\]
which is bounded by $\zeta\left(  2m\right)  $.

\textbf{In summary}, if $0<t<\pi$, then%
\[
\Psi_{T}\left(  t;0\right)  =\sum_{k=0}^{\infty}\frac{\sin\left(
2T\log\left(  \frac{\pi}{t}\left\vert 2k+1\right\vert \right)  \right)
\tan\left(  \frac{t^{2}}{2\pi\left\vert 2k+1\right\vert }\right)  }{2k+1}%
\]
equals
\[
\Psi_{T}\left(  t;0\right)  =\sum_{m=1}^{\infty}\operatorname{Im}\left[
\left(  \frac{\pi}{t}\right)  ^{2Ti}\left(  1-2^{2Ti-2m}\right)  \zeta\left(
2m-2Ti\right)  \right]  c_{m}\left(  \frac{t^{2}}{2\pi}\right)  ^{2m-1}%
\]
which is precisely the same series as in (\ref{Taylor_almost_expansion_H_T(t)}%
), obtained after residue expansion of the inverse Mellin transform
(\ref{Inverse_Mellin_H_T(t)}).

\textbf{Consequently}, if $0<t<\pi$, then comparing the two representations,
written in terms of $\Psi_{T}\left(  t;0\right)  $,
\[
H_{T}\left(  t\right)  =-\frac{\operatorname{Re}\left[  \left(  \frac{\pi}%
{t}\right)  ^{2iT}\left(  1-2^{-1+2iT}\right)  \zeta(1-2iT)\right]  }%
{2\cosh\left(  \pi T\right)  }+\frac{\Psi_{T}\left(  t;0\right)  }{2\sinh\pi
T}%
\]
(\ref{Taylor_almost_expansion_H_T(t)}) and%
\[
H_{T}\left(  t\right)  =\frac{\lim_{\xi\rightarrow\infty}\sin\left(
2T\xi\right)  }{8T\cosh\left(  T\pi\right)  }-\frac{\sum_{k=0}^{\infty}%
\frac{\cos\left(  2T\log\left(  \frac{\pi}{t}\left\vert 2k+1\right\vert
\right)  \right)  }{2k+1}}{2\cosh\left(  T\pi\right)  }+\frac{\Psi_{T}\left(
t;0\right)  }{2\sinh\pi T}%
\]
in (\ref{I_T(t)_integral_absEtaGamma_residue_sums}) of $H_{T}\left(  t\right)
$ indicates that\footnote{Christoph Pieck (private communication) has informed
me that Euler-Maclaurin summation
\[
\sum_{k=0}^{K_{\xi}\left(  t\right)  }\frac{\cos\left(  2T\log\left(
\frac{\pi}{t}\left\vert 2k+1\right\vert \right)  \right)  }{2k+1}%
=\operatorname{Re}\left[  \left(  \frac{\pi}{t}\right)  ^{2iT}\left(
1-2^{-1+2iT}\right)  \zeta(1-2iT)\right]  +\frac{\sin\left(  2T\xi\right)
}{4T}+O\left(  e^{-\xi}\right)
\]
where $K_{\xi}\left(  t\right)  =\left\lfloor \frac{1}{2}\left(  \frac{t}{\pi
}e^{\xi}-1\right)  \right\rfloor $ in (\ref{K_xi}), confirms
(\ref{Zeta(1-2iT)_divergent_series}) if $\xi\rightarrow\infty$.}%
\[
\operatorname{Re}\left[  \left(  \frac{\pi}{t}\right)  ^{2iT}\left(
1-2^{-1+2iT}\right)  \zeta(1-2iT)\right]  =\sum_{k=0}^{\infty}\frac
{\cos\left(  2T\log\left(  \frac{\pi}{t}\left\vert 2k+1\right\vert \right)
\right)  }{2k+1}-\frac{\lim_{\xi\rightarrow\infty}\sin\left(  2T\xi\right)
}{4T}%
\]

\section{Evaluation of the contour integral (\ref{I_T(t)_finite_rectangle})
for $H_{T}\left(  t;\xi\right)  $ in a finite rectangle with length $\xi$ and
height $2\pi$}

\label{sec_residues_contour_int_finite_rectangle}

\subsection{The function $g_{t}\left(  z\right)  =\frac{1}{\left(
1+e^{te^{-z}}\right)  \left(  1+e^{te^{z}}\right)  }$}

\label{sec_properties_function_g_t(z)}The contour integral $\int_{C_{R\left(
\xi,\varsigma\right)  }}\frac{e^{i2Tz}}{\left(  1+e^{te^{-z}}\right)  \left(
1+e^{te^{z}}\right)  }dz$ in (\ref{I_T(t)_finite_rectangle}) requires a study
of the integrand for real $t>0$,%
\[
g_{t}\left(  z\right)  =\frac{1}{\left(  1+e^{te^{-z}}\right)  \left(
1+e^{te^{z}}\right)  }%
\]
which is periodic in $z=x+iy$ with period $2\pi$ for all integers
$j\in\mathbb{Z}$, i.e.%
\[
g_{t}\left(  x+2j\pi i\right)  =\frac{1}{\left(  1+e^{te^{-x}e^{-2j\pi i}%
}\right)  \left(  1+e^{te^{x}e^{2j\pi i}}\right)  }=g_{t}\left(  x\right)
\]
The evenness $g_{t}\left(  z\right)  =g_{t}\left(  -z\right)  $ suggests us to
define
\[
h_{t}\left(  z\right)  =\frac{1}{1+e^{te^{z}}}%
\]
so that%
\[
g_{t}\left(  z\right)  =h_{t}\left(  z\right)  h_{t}\left(  -z\right)
\]

For $z=x+iy$, the function%
\[
h_{t}\left(  z\right)  =\frac{1}{1+e^{te^{x}e^{iy}}}=\frac{1}{1+e^{te^{x}%
\left(  \cos y+i\sin y\right)  }}=\frac{1}{1+e^{te^{x}\cos y}e^{ite^{x}\sin
y}}%
\]
obeys, for all integers $n\in\mathbb{Z}$,%
\[
\lim_{x\rightarrow\infty}h_{t}\left(  x+iy\right)  =0\hspace{1cm}\text{for
}\left(  \frac{4n-1}{2}\right)  \pi<y<\left(  \frac{4n+1}{2}\right)  \pi
\]
i.e. where $\cos y>0$. In particular, if $\cos y=1$ at $y=2j\pi$ for all
integers $j\in\mathbb{Z}$, then $h_{t}\left(  x+2j\pi i\right)  =h_{t}\left(
x\right)  $ is periodic, just as $g_{t}\left(  z\right)  $. Similarly, for
$\cos y<0$, it holds that%
\[
\lim_{x\rightarrow\infty}h_{t}\left(  x+iy\right)  =1\hspace{1cm}\text{for
}\left(  \frac{4n+1}{2}\right)  \pi<y<\left(  \frac{4n+3}{2}\right)  \pi
\]
while, for $\cos\left(  y\right)  =0$ at $y=\left(  \frac{1}{2}+l\right)  \pi$
for all integers $l\in\mathbb{Z}$,%
\[
\lim_{x\rightarrow\infty}h_{t}\left(  z\right)  =\frac{1}{1+e^{\pm ite^{x}}}%
\]
the limit is bounded, but not defined. While $h_{t}\left(  z\right)
=1-h_{-t}\left(  z\right)  $ for the parameter $t$, the limit $x$ in the other
direction towards $-\infty$ is%
\[
\lim_{x\rightarrow-\infty}h_{t}\left(  x+iy\right)  =\frac{1}{1+e^{te^{x}\cos
y}e^{ite^{x}\sin y}}=1
\]
for any $y$.

\textbf{In summary}, the even and periodic function $g_{t}\left(  z\right)
=h_{t}\left(  z\right)  h_{t}\left(  -z\right)  $ has the limit behavior, for
all integers $n\in\mathbb{Z}$,%
\[
\lim_{x\rightarrow\pm\infty}g_{t}\left(  x+iy\right)  =0\hspace{1cm}\text{for
}\left(  \frac{4n-1}{2}\right)  \pi<y<\left(  \frac{4n+1}{2}\right)  \pi
\]
i.e. where $\cos y>0$. Similarly, for $\cos y<0$, it holds that%
\[
\lim_{x\rightarrow\pm\infty}g_{t}\left(  x+iy\right)  =1\hspace{1cm}\text{for
}\left(  \frac{4n+1}{2}\right)  \pi<y<\left(  \frac{4n+3}{2}\right)  \pi
\]
while, for $\cos\left(  y\right)  =0$ at $y=\left(  \frac{1}{2}+l\right)  \pi$
for all integer $l\in\mathbb{Z}$,%
\[
\lim_{x\rightarrow\pm\infty}g_{t}\left(  z\right)  =\frac{1}{1+e^{\pm ite^{x}%
}}\text{: bounded, but undefined}%
\]

\subsection{Exploiting periodicity of $g_{t}\left(  x+2j\pi i\right)
=g_{t}\left(  x\right)  $}

\label{sec_zeros_rectangle}We concentrate first on
(\ref{I_T(t)_finite_rectangle}) in an entirely finite setting. We exploit the
periodicity of $g_{t}\left(  x+2j\pi i\right)  =g_{t}\left(  x\right)  $ for
integers $j\in\mathbb{Z}$ and choose $\varsigma=2\pi$ in
(\ref{I_T(t)_finite_rectangle}), which results in
\begin{align}
\int_{C_{R}\left(  \xi,2\pi\right)  }\frac{e^{i2Tz}}{\left(  1+e^{te^{-z}%
}\right)  \left(  1+e^{te^{z}}\right)  }dz  &  =\left(  1-e^{-4T\pi}\right)
\int_{-\xi}^{\xi}\frac{e^{i2Tx}}{\left(  1+e^{te^{-x}}\right)  \left(
1+e^{te^{x}}\right)  }dx\label{I_T(t)_Finite_Rectangle}\\
&  -2\operatorname{Im}\left(  e^{i2T\xi}\int_{0}^{2\pi}\frac{e^{-2Ty}}{\left(
1+e^{te^{-\xi}e^{-iy}}\right)  \left(  1+e^{te^{\xi}e^{iy}}\right)  }dy\right)
\nonumber
\end{align}
In other words, the periodicity of $g_{t}\left(  z\right)  $ along the
imaginary axis $y=\operatorname{Im}z$ allows us to concentrate on 1 period.

Only if $t>0$ in $g_{t}\left(  x\right)  $, the rectangular contour
$C_{R}\left(  \xi,2\pi\right)  $ with length $2\xi$ and height $2\pi$ encloses
simples poles on the line $\operatorname{Im}\left(  z\right)  =\frac{\pi}{2}$
and $\operatorname{Im}\left(  z\right)  =\frac{3\pi}{2}$ with absolute value
of the real part bounded by $\xi$. The poles of $g_{t}\left(  z\right)  $ with
imaginary part smaller than $2\pi$ are the the zeros $z_{+}\left(  k\right)  $
of $1+e^{te^{z}}$ (satisfying $e^{te^{z}}=-1=e^{i\pi\left(  2k+1\right)  }$
and, thus, $e^{z}=i\frac{\pi}{t}\left(  2k+1\right)  =\frac{\pi}{t}\left\vert
2k+1\right\vert e^{i\frac{\pi}{2}\left(  1+2\;1_{\left\{  k<0\right\}
}\right)  }$) at
\[
z_{+}^{\left(  1\right)  }\left(  k\right)  =z_{1}\left(  k\right)
=\log\left(  \frac{\pi}{t}\left\vert 2k+1\right\vert \right)  +i\frac{\pi}%
{2}\hspace{1cm}\text{for }k\geq0
\]
and
\[
z_{+}^{\left(  2\right)  }\left(  k\right)  =z_{2}\left(  k\right)
=\log\left(  \frac{\pi}{t}\left\vert 2k+1\right\vert \right)  +i\frac{3\pi}%
{2}\hspace{1cm}\text{for }k<0
\]
and the zeros $z_{-}\left(  k\right)  $ of $\left(  1+e^{te^{-z}}\right)  $
at
\[
z_{-}^{\left(  3\right)  }\left(  k\right)  =z_{3}\left(  k\right)
=-\log\left(  \frac{\pi}{t}\left\vert 2k+1\right\vert \right)  +i\frac{3\pi
}{2}\hspace{1cm}\text{for }k\geq0
\]
and
\[
z_{-}^{\left(  4\right)  }\left(  k\right)  =z_{4}\left(  k\right)
=-\log\left(  \frac{\pi}{t}\left\vert 2k+1\right\vert \right)  +i\frac{\pi}%
{2}\hspace{1cm}\text{for }k<0
\]
Now, for $k\geq1$, we have $\log\left(  \frac{\pi}{t}\left\vert
1-2k\right\vert \right)  =\log\left(  \frac{\pi}{t}\left\vert 2k-1\right\vert
\right)  $. Let $k^{\prime}=k-1$, then $k^{\prime}\geq0$ and $\log\left(
\frac{\pi}{t}\left\vert 2k+1\right\vert \right)  =\log\left(  \frac{\pi}%
{t}\left(  2k^{\prime}+1\right)  \right)  $ without absolute value sign at the
right-hand side, so that (again replacing $k^{\prime}$ by $k$)
\[
z_{4}\left(  k\right)  =-\log\left(  \frac{\pi}{t}\left(  2k+1\right)
\right)  +i\frac{\pi}{2}\hspace{1cm}\text{for }k\geq0\text{ }%
\]
which establishes again symmetry around the imaginary axis (due to
$g_{t}\left(  z\right)  =g_{t}\left(  -z\right)  $). Hence, for clarity, we
summarize the list of zeros for integers $k\geq0$,%
\begin{align*}
z_{1}\left(  k\right)   &  =\log\left(  \frac{\pi}{t}\left(  2k+1\right)
\right)  +i\frac{\pi}{2}\\
z_{2}\left(  k\right)   &  =\log\left(  \frac{\pi}{t}\left(  2k+1\right)
\right)  +i\frac{3\pi}{2}\\
z_{3}\left(  k\right)   &  =-\log\left(  \frac{\pi}{t}\left(  2k+1\right)
\right)  +i\frac{3\pi}{2}\\
z_{4}\left(  k\right)   &  =-\log\left(  \frac{\pi}{t}\left(  2k+1\right)
\right)  +i\frac{\pi}{2}%
\end{align*}

\textbf{Multiplicity of the zeros}. The sets $\left\{  z_{1}\left(  k\right)
,z_{2}\left(  k\right)  \right\}  $ are strictly increasing in $k$. Similarly,
the sets $\left\{  z_{3}\left(  k\right)  ,z_{4}\left(  k\right)  \right\}  $
are strictly decreasing in $k$. If $\frac{\pi}{t}\left\vert 2k+1\right\vert
>1$ or $\pi\left\vert 2k+1\right\vert >t$, then there is no possible overlap
between zeros $z_{1}\left(  k\right)  $ and $z_{4}\left(  k\right)  $ (and
entirely similar for the the zeros $z_{2}\left(  k\right)  $ and $z_{3}\left(
k\right)  $ on the line $\operatorname{Im}\left(  z\right)  =\frac{3\pi}{2}$),
because $\operatorname{Re}\left(  z_{1}\left(  k\right)  \right)  >0$, while
$\operatorname{Re}\left(  z_{4}\left(  k\right)  \right)  <0$. If $0<\frac
{\pi}{t}\left\vert 2k+1\right\vert <1$ or $t>\pi\left\vert 2k+1\right\vert $,
on the other hand, then the logarithm is negative, in which case there exist
zeros with multiplicity two if%
\[
\operatorname{Re}\left(  z_{1}\left(  k\right)  \right)  =\operatorname{Re}%
\left(  z_{4}\left(  l\right)  \right)
\]
(and at the same time $\operatorname{Re}\left(  z_{2}\left(  k\right)
\right)  =\operatorname{Re}\left(  z_{3}\left(  l\right)  \right)  $) or%
\[
\log\left(  \frac{\pi}{t}\left\vert 2k+1\right\vert \right)  =-\log\left(
\frac{\pi}{t}\left\vert 2l+1\right\vert \right)
\]
which is equivalent to%
\[
\log\left(  \pi^{2}\left\vert 2k+1\right\vert \left\vert 2l+1\right\vert
\right)  =\log\left(  t^{2}\right)
\]
Hence, if $t^{2}=$ $\pi^{2}\left\vert 2k+1\right\vert \left\vert
2l+1\right\vert $, then $g_{t}\left(  z\right)  $ has poles, both on the line
$\operatorname{Im}\left(  z\right)  =\frac{\pi}{2}$ and $\operatorname{Im}%
\left(  z\right)  =\frac{3\pi}{2}$, with multiplicity two! We defer the
situation of doubles poles at the moment and continue with simple poles.

\textbf{Zeros within the rectangle }$\left(  \xi,2\pi\right)  $. All zeros
with real part smaller than $\xi$ (as well as their symmetry partners with
negative real parts due evenness of $g_{T}\left(  z\right)  $) are enclosed by
the rectangular contour. Hence,%
\[
\log\left(  \frac{\pi}{t}\left(  2k+1\right)  \right)  <\xi
\]
or%
\[
k<\frac{1}{2}\left(  \frac{t}{\pi}e^{\xi}-1\right)
\]
We denote the integer
\begin{equation}
K_{\xi}\left(  t\right)  =\left\lfloor \frac{1}{2}\left(  \frac{t}{\pi}e^{\xi
}-1\right)  \right\rfloor \label{K_xi}%
\end{equation}
which is the largest integer for which the zeros $z\left(  k\right)  $ of
$\frac{1}{g_{t}\left(  z\right)  }$ lie inside the rectangle $R\left(
\xi,2\pi\right)  $ in the complex plane with corner points $\left(
\xi,0\right)  ,\left(  \xi,2\pi\right)  $,$\left(  -\xi,2\pi\right)
$,$\left(  -\xi,0\right)  $.

\subsubsection{The residue sums}

Cauchy's residue theorem \cite{Titchmarshfunctions} states that, for real
$t>0$ and $T\geq0$,
\[
\int_{C_{R}\left(  \xi,2\pi\right)  }\frac{e^{i2Tz}}{\left(  1+e^{te^{-z}%
}\right)  \left(  1+e^{te^{z}}\right)  }dz=2\pi i\sum_{z\left(  k\right)  \in
R\left(  \xi,2\pi\right)  }\text{Res}_{z\rightarrow z\left(  k\right)  }%
\frac{e^{i2Tz}}{\left(  1+e^{te^{-z}}\right)  \left(  1+e^{te^{z}}\right)  }%
\]
which is specified, for the single poles, as%
\begin{align*}
\int_{C_{R}\left(  \xi,2\pi\right)  }\frac{e^{i2Tz}}{\left(  1+e^{te^{-z}%
}\right)  \left(  1+e^{te^{z}}\right)  }dz  &  =2\pi i\sum_{k=0}^{K_{\xi
}\left(  t\right)  }\lim_{z\rightarrow z_{1}\left(  k\right)  }\frac{e^{i2Tz}%
}{\left(  1+e^{te^{-z}}\right)  }\frac{\left(  z-z_{1}\left(  k\right)
\right)  }{\left(  1+e^{te^{z}}\right)  }\\
&  +2\pi i\sum_{k=0}^{K_{\xi}\left(  t\right)  }\lim_{z\rightarrow
z_{2}\left(  k\right)  }\frac{e^{i2Tz}}{\left(  1+e^{te^{-z}}\right)  }%
\frac{\left(  z-z_{2}\left(  k\right)  \right)  }{\left(  1+e^{te^{z}}\right)
}\\
&  +2\pi i\sum_{k=0}^{K_{\xi}\left(  t\right)  }\lim_{z\rightarrow
z_{3}\left(  k\right)  }\frac{e^{i2Tz}}{\left(  1+e^{te^{z}}\right)  }%
\frac{\left(  z-z_{3}\left(  k\right)  \right)  }{\left(  1+e^{te^{-z}%
}\right)  }\\
&  +2\pi i\sum_{k=0}^{K_{\xi}\left(  t\right)  }\lim_{z\rightarrow
z_{4}\left(  k\right)  }\frac{e^{i2Tz}}{\left(  1+e^{te^{z}}\right)  }%
\frac{\left(  z-z_{4}\left(  k\right)  \right)  }{\left(  1+e^{te^{-z}%
}\right)  }%
\end{align*}

Now, with de L'Hospital's rule for a zero $y$ of both numerator and
denominator, $\lim_{z\rightarrow y}\frac{\left(  z-y\right)  }{\left(
1+e^{te^{\pm z}}\right)  }=\lim_{z\rightarrow y}\frac{1}{\pm te^{\pm
z}e^{te^{\pm z}}}$, we find for $z_{1}\left(  k\right)  =\log\left(  \frac
{\pi}{t}\left(  2k+1\right)  \right)  +i\frac{\pi}{2}$,%
\begin{align*}
L_{\left(  1\right)  }  &  =\lim_{z\rightarrow z_{1}\left(  k\right)  }%
\frac{e^{i2Tz}}{\left(  1+e^{te^{-z}}\right)  }\frac{\left(  z-z_{1}\left(
k\right)  \right)  }{\left(  1+e^{te^{z}}\right)  }\\
&  =\frac{e^{i2T\left(  \log\left(  \frac{\pi}{t}\left(  2k+1\right)  \right)
+i\pi\left(  \frac{1}{2}\right)  \right)  }}{\left(  1+e^{te^{-\log\left(
\frac{\pi}{t}\left(  2k+1\right)  \right)  -i\pi\left(  \frac{1}{2}\right)  }%
}\right)  }\frac{1}{te^{\log\left(  \frac{\pi}{t}\left(  2k+1\right)  \right)
+i\pi\left(  \frac{1}{2}\right)  }e^{te^{\log\left(  \frac{\pi}{t}\left(
2k+1\right)  \right)  +i\pi\left(  \frac{1}{2}\right)  }}}\\
&  =\frac{\left(  \frac{\pi}{t}\left(  2k+1\right)  \right)  ^{2Ti}e^{-T\pi}%
}{\left(  1+e^{-ite^{-\log\left(  \frac{\pi}{t}\left(  2k+1\right)  \right)
}}\right)  ite^{\log\left(  \frac{\pi}{t}\left(  2k+1\right)  \right)
}e^{ite^{\log\left(  \frac{\pi}{t}\left(  2k+1\right)  \right)  }}}\\
&  =\frac{\left(  \frac{\pi}{t}\left(  2k+1\right)  \right)  ^{2Ti}e^{-T\pi}%
}{i\pi\left(  1+e^{-i\frac{t^{2}}{\pi\left(  2k+1\right)  }}\right)  \left(
2k+1\right)  e^{i\pi\left(  2k+1\right)  }}=-\frac{e^{-T\pi}\left(  \frac{\pi
}{t}\left(  2k+1\right)  \right)  ^{2Ti}}{i\pi\left(  1+e^{-i\frac{t^{2}}%
{\pi\left(  2k+1\right)  }}\right)  \left(  2k+1\right)  }%
\end{align*}
Analogously, we find for $z_{2}\left(  k\right)  =\log\left(  \frac{\pi}%
{t}\left(  2k+1\right)  \right)  +i\frac{3\pi}{2}$,%
\[
L_{\left(  2\right)  }=\lim_{z\rightarrow z_{2}\left(  k\right)  }%
\frac{e^{i2Tz}}{\left(  1+e^{te^{-z}}\right)  }\frac{\left(  z-z_{2}\left(
k\right)  \right)  }{\left(  1+e^{te^{z}}\right)  }=\frac{e^{-3T\pi}\left(
\frac{\pi}{t}\left(  2k+1\right)  \right)  ^{2Ti}}{i\pi\left(  1+e^{i\frac
{t^{2}}{\pi\left(  2k+1\right)  }}\right)  \left(  2k+1\right)  }%
\]
For $z_{3}\left(  k\right)  =-\log\left(  \frac{\pi}{t}\left(  2k+1\right)
\right)  +i\frac{3\pi}{2}$, the residue is
\[
L_{\left(  3\right)  }=\lim_{z\rightarrow z_{3}\left(  k\right)  }%
\frac{e^{i2Tz}}{\left(  1+e^{te^{z}}\right)  }\frac{\left(  z-z_{3}\left(
k\right)  \right)  }{\left(  1+e^{te^{-z}}\right)  }=\frac{e^{-3T\pi}\left(
\frac{\pi}{t}\left(  2k+1\right)  \right)  ^{-2Ti}}{\left(  1+e^{-i\frac
{t^{2}}{\pi\left(  2k+1\right)  }}\right)  i\pi\left(  2k+1\right)  }%
\]
and for $z_{4}\left(  k\right)  =-\log\left(  \frac{\pi}{t}\left(
2k+1\right)  \right)  +i\frac{\pi}{2}$,%
\[
L_{\left(  4\right)  }=\lim_{z\rightarrow z_{4}\left(  k\right)  }%
\frac{e^{i2Tz}}{\left(  1+e^{te^{z}}\right)  }\frac{\left(  z-z_{4}\left(
k\right)  \right)  }{\left(  1+e^{te^{-z}}\right)  }=-\frac{e^{-T\pi}\left(
\frac{\pi}{t}\left(  2k+1\right)  \right)  ^{-2Ti}}{\left(  1+e^{i\frac{t^{2}%
}{\pi\left(  2k+1\right)  }}\right)  i\pi\left(  2k+1\right)  }%
\]
Inserting all residues yields%
\begin{align*}
\int_{C_{C_{R}\left(  \xi,2\pi\right)  }}\frac{e^{i2Tz}}{\left(  1+e^{te^{-z}%
}\right)  \left(  1+e^{te^{z}}\right)  }dz  &  =-2e^{-T\pi}\sum_{k=0}^{K_{\xi
}\left(  t\right)  }\frac{\left(  \frac{\pi}{t}\left(  2k+1\right)  \right)
^{2Ti}}{\left(  1+e^{-i\frac{t^{2}}{\pi\left(  2k+1\right)  }}\right)  \left(
2k+1\right)  }-2e^{-T\pi}\sum_{k=0}^{K_{\xi}\left(  t\right)  }\frac{\left(
\frac{\pi}{t}\left(  2k+1\right)  \right)  ^{-2Ti}}{\left(  1+e^{i\frac{t^{2}%
}{\pi\left(  2k+1\right)  }}\right)  \left(  2k+1\right)  }\\
&  +2e^{-3T\pi}\sum_{k=0}^{K_{\xi}\left(  t\right)  }\frac{\left(  \frac{\pi
}{t}\left(  2k+1\right)  \right)  ^{2Ti}}{\left(  1+e^{i\frac{t^{2}}%
{\pi\left(  2k+1\right)  }}\right)  \left(  2k+1\right)  }+2e^{-3T\pi}%
\sum_{k=0}^{K_{\xi}\left(  t\right)  }\frac{\left(  \frac{\pi}{t}\left(
2k+1\right)  \right)  ^{-2Ti}}{\left(  1+e^{-i\frac{t^{2}}{\pi\left(
2k+1\right)  }}\right)  \left(  2k+1\right)  }%
\end{align*}
\textbf{In summary}, the residue sum of the complex integral associated to
$H_{T}\left(  t\right)  $ is, with $K_{\xi}\left(  t\right)  =\left\lfloor
\frac{1}{2}\left(  \frac{t}{\pi}e^{\xi}-1\right)  \right\rfloor $ in
(\ref{K_xi}) and for real $t>0$ and $T\geq0$,%
\begin{align}
\int_{C_{C_{R}\left(  \xi,2\pi\right)  }}\frac{e^{i2Tz}}{\left(  1+e^{te^{-z}%
}\right)  \left(  1+e^{te^{z}}\right)  }dz  &  =-2e^{-T\pi}\sum_{k=0}^{K_{\xi
}\left(  t\right)  }\frac{\frac{\left(  \frac{\pi}{t}\left(  2k+1\right)
\right)  ^{2Ti}}{1+e^{-i\frac{t^{2}}{\pi\left(  2k+1\right)  }}}+\frac{\left(
\frac{\pi}{t}\left(  2k+1\right)  \right)  ^{-2Ti}}{1+e^{i\frac{t^{2}}%
{\pi\left(  2k+1\right)  }}}}{\left(  2k+1\right)  }%
\label{residue_sum_complex_integral_associated_H_T(t)}\\
&  +2e^{-3T\pi}\sum_{k=0}^{K_{\xi}\left(  t\right)  }\frac{\frac{\left(
\frac{\pi}{t}\left(  2k+1\right)  \right)  ^{2Ti}}{1+e^{i\frac{t^{2}}%
{\pi\left(  2k+1\right)  }}}+\frac{\left(  \frac{\pi}{t}\left(  2k+1\right)
\right)  ^{-2Ti}}{1+e^{-i\frac{t^{2}}{\pi\left(  2k+1\right)  }}}}{\left(
2k+1\right)  }\nonumber
\end{align}

\subsubsection{Simplifying the residue sums in
(\ref{residue_sum_complex_integral_associated_H_T(t)})}

\label{sec_simplifying_residue_sums_H_T(t)}A) We can write the $k$-th term in
the first residue sum as%
\begin{align*}
W_{k}\left(  t\right)   &  =\frac{\left(  \frac{\pi}{t}\left\vert
2k+1\right\vert \right)  ^{2Ti}}{1+e^{-i\frac{t^{2}}{\pi\left\vert
2k+1\right\vert }}}+\frac{\left(  \frac{\pi}{t}\left\vert 2k+1\right\vert
\right)  ^{-2Ti}}{1+e^{i\frac{t^{2}}{\pi\left\vert 2k+1\right\vert }}}%
=\frac{\left(  \frac{\pi}{t}\left\vert 2k+1\right\vert \right)  ^{2Ti}\left(
1+e^{i\frac{t^{2}}{\pi\left\vert 2k+1\right\vert }}\right)  +\left(  \frac
{\pi}{t}\left\vert 2k+1\right\vert \right)  ^{-2Ti}\left(  1+e^{-i\frac{t^{2}%
}{\pi\left\vert 2k+1\right\vert }}\right)  }{\left(  1+e^{-i\frac{t^{2}}%
{\pi\left\vert 2k+1\right\vert }}\right)  \left(  1+e^{i\frac{t^{2}}%
{\pi\left\vert 2k+1\right\vert }}\right)  }\\
&  =\frac{\left(  \frac{\pi}{t}\left\vert 2k+1\right\vert \right)
^{2Ti}+\left(  \frac{\pi}{t}\left\vert 2k+1\right\vert \right)  ^{-2Ti}%
+\left(  \frac{\pi}{t}\left\vert 2k+1\right\vert \right)  ^{2Ti}%
e^{i\frac{t^{2}}{\pi\left\vert 2k+1\right\vert }}+\left(  \frac{\pi}%
{t}\left\vert 2k+1\right\vert \right)  ^{-2Ti}e^{-i\frac{t^{2}}{\pi\left\vert
2k+1\right\vert }}}{1+e^{-i\frac{t^{2}}{\pi\left\vert 2k+1\right\vert }%
}+e^{i\frac{t^{2}}{\pi\left\vert 2k+1\right\vert }}+1}\\
&  =\frac{e^{2Ti\log\left(  \frac{\pi}{t}\left\vert 2k+1\right\vert \right)
}+e^{-2Ti\log\left(  \frac{\pi}{t}\left\vert 2k+1\right\vert \right)
}+e^{i\left(  2T\log\left(  \frac{\pi}{t}\left\vert 2k+1\right\vert \right)
+\frac{t^{2}}{\pi\left\vert 2k+1\right\vert }\right)  }+e^{-i\left(
2T\log\left(  \frac{\pi}{t}\left\vert 2k+1\right\vert \right)  +\frac{t^{2}%
}{\pi\left\vert 2k+1\right\vert }\right)  }}{2+2\cos\left(  \frac{t^{2}}%
{\pi\left\vert 2k+1\right\vert }\right)  }\\
&  =\frac{\cos\left(  2T\log\left(  \frac{\pi}{t}\left\vert 2k+1\right\vert
\right)  \right)  +\cos\left(  2T\log\left(  \frac{\pi}{t}\left\vert
2k+1\right\vert \right)  +\frac{t^{2}}{\pi\left\vert 2k+1\right\vert }\right)
}{1+\cos\left(  \frac{t^{2}}{\pi\left\vert 2k+1\right\vert }\right)  }%
\end{align*}
Also, with $\cos p+\cos q=2\cos\frac{p+q}{2}\cos\frac{p-q}{2}$ and
$1+\cos\left(  \frac{t^{2}}{\pi\left\vert 2k+1\right\vert }\right)  =2\cos
^{2}\left(  \frac{t^{2}}{2\pi\left\vert 2k+1\right\vert }\right)  $, we have%
\begin{align*}
W_{k}\left(  t\right)   &  =\frac{2\cos\left(  2T\log\left(  \frac{\pi}%
{t}\left\vert 2k+1\right\vert \right)  +\frac{t^{2}}{2\pi\left\vert
2k+1\right\vert }\right)  \cos\left(  \frac{t^{2}}{2\pi\left\vert
2k+1\right\vert }\right)  }{1+\cos\left(  \frac{t^{2}}{\pi\left\vert
2k+1\right\vert }\right)  }\\
&  =\frac{\cos\left(  2T\log\left(  \frac{\pi}{t}\left\vert 2k+1\right\vert
\right)  +\frac{t^{2}}{2\pi\left\vert 2k+1\right\vert }\right)  }{\cos\left(
\frac{t^{2}}{2\pi\left\vert 2k+1\right\vert }\right)  }%
\end{align*}
In summary, the first residue sum in
(\ref{residue_sum_complex_integral_associated_H_T(t)}) equals
\begin{equation}
W_{k}\left(  t\right)  =\frac{\left(  \frac{\pi}{t}\left\vert 2k+1\right\vert
\right)  ^{2Ti}}{1+e^{-i\frac{t^{2}}{\pi\left\vert 2k+1\right\vert }}}%
+\frac{\left(  \frac{\pi}{t}\left\vert 2k+1\right\vert \right)  ^{-2Ti}%
}{1+e^{i\frac{t^{2}}{\pi\left\vert 2k+1\right\vert }}}=\frac{\cos\left(
2T\log\left(  \frac{\pi}{t}\left\vert 2k+1\right\vert \right)  +\frac{t^{2}%
}{2\pi\left\vert 2k+1\right\vert }\right)  }{\cos\left(  \frac{t^{2}}%
{2\pi\left\vert 2k+1\right\vert }\right)  } \label{def_W_k(t)}%
\end{equation}
Further,%
\begin{align*}
W_{k}\left(  t\right)   &  =\frac{\cos\left(  2T\log\left(  \frac{\pi}%
{t}\left\vert 2k+1\right\vert \right)  \right)  \cos\left(  \frac{t^{2}}%
{2\pi\left\vert 2k+1\right\vert }\right)  -\sin\left(  2T\log\left(  \frac
{\pi}{t}\left\vert 2k+1\right\vert \right)  \right)  \sin\left(  \frac{t^{2}%
}{2\pi\left\vert 2k+1\right\vert }\right)  }{\cos\left(  \frac{t^{2}}%
{2\pi\left\vert 2k+1\right\vert }\right)  }\\
&  =\cos\left(  2T\log\left(  \frac{\pi}{t}\left\vert 2k+1\right\vert \right)
\right)  -\sin\left(  2T\log\left(  \frac{\pi}{t}\left\vert 2k+1\right\vert
\right)  \right)  \tan\left(  \frac{t^{2}}{2\pi\left\vert 2k+1\right\vert
}\right)
\end{align*}

Similarly, the $k$-th term in the second residue sum is%
\[
V_{k}\left(  t\right)  =\frac{\left(  \frac{\pi}{t}\left\vert 2k+1\right\vert
\right)  ^{2Ti}}{1+e^{i\frac{t^{2}}{\pi\left\vert 2k+1\right\vert }}}%
+\frac{\left(  \frac{\pi}{t}\left\vert 2k+1\right\vert \right)  ^{-2Ti}%
}{1+e^{-i\frac{t^{2}}{\pi\left\vert 2k+1\right\vert }}}%
\]
which is%
\[
V_{k}\left(  t\right)  =\cos\left(  2T\log\left(  \frac{\pi}{t}\left\vert
2k+1\right\vert \right)  \right)  +\sin\left(  2T\log\left(  \frac{\pi}%
{t}\left\vert 2k+1\right\vert \right)  \right)  \tan\left(  \frac{t^{2}}%
{2\pi\left\vert 2k+1\right\vert }\right)
\]

B) After combining all residues sums, we have%
\begin{align*}
\int_{C_{C_{R}\left(  \xi,2\pi\right)  }}\frac{e^{i2Tz}}{\left(  1+e^{te^{-z}%
}\right)  \left(  1+e^{te^{z}}\right)  }dz  &  =-2e^{-T\pi}\sum_{k=0}^{K_{\xi
}\left(  t\right)  }\frac{\cos\left(  2T\log\left(  \frac{\pi}{t}\left\vert
2k+1\right\vert \right)  \right)  -\sin\left(  2T\log\left(  \frac{\pi}%
{t}\left\vert 2k+1\right\vert \right)  \right)  \tan\left(  \frac{t^{2}}%
{2\pi\left\vert 2k+1\right\vert }\right)  }{\left(  2k+1\right)  }\\
&  +2e^{-3T\pi}\sum_{k=0}^{K_{\xi}\left(  t\right)  }\frac{\cos\left(
2T\log\left(  \frac{\pi}{t}\left\vert 2k+1\right\vert \right)  \right)
+\sin\left(  2T\log\left(  \frac{\pi}{t}\left\vert 2k+1\right\vert \right)
\right)  \tan\left(  \frac{t^{2}}{2\pi\left\vert 2k+1\right\vert }\right)
}{\left(  2k+1\right)  }%
\end{align*}
which is rewritten as%

\begin{align}
\int_{C_{C_{R}\left(  \xi,2\pi\right)  }}\frac{e^{i2Tz}}{\left(  1+e^{te^{-z}%
}\right)  \left(  1+e^{te^{z}}\right)  }dz  &  =-2e^{-T\pi}\left(
1-e^{-2T\pi}\right)  \sum_{k=0}^{K_{\xi}\left(  t\right)  }\frac{\cos\left(
2T\log\left(  \frac{\pi}{t}\left\vert 2k+1\right\vert \right)  \right)
}{\left(  2k+1\right)  }\nonumber\\
&  \hspace{0.5cm}+2e^{-T\pi}\left(  1+e^{-2T\pi}\right)  \sum_{k=0}^{K_{\xi
}\left(  t\right)  }\frac{\sin\left(  2T\log\left(  \frac{\pi}{t}\left\vert
2k+1\right\vert \right)  \right)  \tan\left(  \frac{t^{2}}{2\pi\left\vert
2k+1\right\vert }\right)  }{\left(  2k+1\right)  }
\label{residue_sum_complex_integral_finite_H_T(t)_exact}%
\end{align}

C) Alternatively, for large $T$ in
(\ref{residue_sum_complex_integral_associated_H_T(t)}), only the sum
$W_{k}\left(  t\right)  $ in (\ref{def_W_k(t)}) with prefactor $e^{-T\pi}$
will dominate,%
\begin{equation}
\int_{C_{C_{R}\left(  \xi,2\pi\right)  }}\frac{e^{i2Tz}}{\left(  1+e^{te^{-z}%
}\right)  \left(  1+e^{te^{z}}\right)  }dz=-2e^{-T\pi}\sum_{k=0}^{K_{\xi
}\left(  t\right)  }\frac{\cos\left(  2T\log\left(  \frac{\pi}{t}\left\vert
2k+1\right\vert \right)  +\frac{t^{2}}{2\pi\left\vert 2k+1\right\vert
}\right)  }{\left(  2k+1\right)  \cos\left(  \frac{t^{2}}{2\pi\left\vert
2k+1\right\vert }\right)  }+O\left(  e^{-3T\pi}\right)
\label{residue_sum_complex_integral_finite_H_T(t)_order(exp(-Tpi))}%
\end{equation}

\section{The functional equation of $\eta(s)$}

\label{sec_functiona_eq_Eta_function}The functional equation of the Eta
function $\eta(s)=(1-2^{1-s})\zeta(s)$ is (see e.g. \cite{Titchmarshzeta})
\begin{equation}
\eta(s)=\frac{1-2^{1-s}}{1-2^{s}}\,\frac{\left(  2\pi\right)  ^{s}}{\pi}%
\,\sin\frac{\pi}{2}s\,\Gamma(1-s)\;\eta(1-s) \label{func_eq_eta_explicit}%
\end{equation}
A rewriting of (\ref{func_eq_eta_explicit}) is%
\begin{equation}
\eta(s)\Gamma(s)=-\frac{\pi^{s}}{\cos\left(  \frac{\pi}{2}s\right)  }\left(
1-2^{-1+s}\right)  \zeta\left(  1-s\right)  \label{func_eq_Eta_in_zeta}%
\end{equation}

The Dirichlet series $\sum_{k=0}^{\infty}\frac{1}{\left(  2k+1\right)  ^{z}%
}=\left(  1-2^{-z}\right)  \zeta\left(  z\right)  $ is only convergent for
$\operatorname{Re}\left(  z\right)  >1$ and follows from $\zeta\left(
z\right)  =\sum_{k=0}^{\infty}\frac{1}{\left(  2k+1\right)  ^{z}}+\sum
_{k=1}^{\infty}\frac{1}{\left(  2k\right)  ^{z}}=\sum_{k=0}^{\infty}\frac
{1}{\left(  2k+1\right)  ^{z}}+\frac{1}{2^{z}}\zeta\left(  z\right)  $.

\subsection{Functional equation for the square of the absolute value of the
Eta-function}

\label{sec_func_eq_square}Invoking the functional equation
(\ref{func_eq_eta_explicit}) yields%
\begin{align*}
\left\vert \eta\left(  1-\sigma+iT\right)  \right\vert ^{2}  &  =\eta
(1-\sigma+iT)\eta(1-\sigma-iT)\\
&  =\frac{1-2^{\sigma-iT}}{1-2^{1-\sigma+iT}}\,\frac{\left(  2\pi\right)
^{1-\sigma+iT}}{\pi}\,\cos\left(  \frac{\pi}{2}\left(  \sigma-iT\right)
\right)  \,\Gamma(\sigma-iT)\;\eta(\sigma-iT)\\
&  \hspace{0.5cm}\times\frac{1-2^{\sigma+iT}}{1-2^{1-\sigma-iT}}%
\,\frac{\left(  2\pi\right)  ^{1-\sigma-iT}}{\pi}\,\cos\left(  \frac{\pi}%
{2}\left(  \sigma+iT\right)  \right)  \,\Gamma(\sigma+iT)\;\eta(\sigma
+iT)\eta(1-\sigma-iT)\\
&  =\frac{\left(  1-2^{\sigma-iT}\right)  \left(  1-2^{\sigma+iT}\right)
}{\left(  1-2^{1-\sigma+iT}\right)  \left(  1-2^{1-\sigma-iT}\right)  }%
\frac{\left(  2\pi\right)  ^{2-2\sigma}}{\pi^{2}}\,\cos\left(  \frac{\pi}%
{2}\left(  \sigma-iT\right)  \right)  \cos\left(  \frac{\pi}{2}\left(
\sigma+iT\right)  \right) \\
&  \hspace{0.5cm}\times\,\left\vert \Gamma\left(  \sigma+iT\right)
\right\vert ^{2}\;\left\vert \eta\left(  \sigma+iT\right)  \right\vert ^{2}%
\end{align*}
With $\cos(A+B)+\cos(A-B)=2\cos A\cos B$, we have%
\begin{align*}
\left\vert \eta\left(  1-\sigma+iT\right)  \right\vert ^{2}  &  =2\left(
2\pi\right)  ^{-2\sigma}\frac{1-2^{\sigma}\left(  e^{iT\log2}+e^{-iT\log
2}\right)  +2^{2\sigma}}{1-2^{1-\sigma}\left(  e^{-iT\log2}+e^{iT\log
2}\right)  +2^{2\left(  1-\sigma\right)  }}\left(  \cos\left(  \pi
\sigma\right)  +\cosh\left(  \pi T\right)  \right)  \,\\
&  \hspace{0.5cm}\times\left\vert \Gamma\left(  \sigma+iT\right)  \right\vert
^{2}\;\left\vert \eta\left(  \sigma+iT\right)  \right\vert ^{2}%
\end{align*}
Finally, the functional equation for the square of the absolute value of
$\eta\left(  \sigma+iT\right)  $ is
\begin{equation}
\left\vert \eta\left(  1-\sigma+iT\right)  \right\vert ^{2}=2\left(
2\pi\right)  ^{-2\sigma}C\left(  \sigma\right)  \left(  \cos\left(  \pi
\sigma\right)  +\cosh\left(  \pi T\right)  \right)  \,\left\vert \Gamma\left(
\sigma+iT\right)  \right\vert ^{2}\;\left\vert \eta\left(  \sigma+iT\right)
\right\vert ^{2} \label{func_eq_abs_eta^2}%
\end{equation}
where%
\[
C\left(  \sigma\right)  =\frac{1-2^{1+\sigma}\cos\left(  T\log2\right)
+2^{2\sigma}}{1-2^{1+\left(  1-\sigma\right)  }\cos\left(  T\log2\right)
+2^{2\left(  1-\sigma\right)  }}=\frac{1}{C\left(  1-\sigma\right)  }%
\]
is $O\left(  1\right)  $ in $T$.

\subsection{Large order estimate of the functional equation of $\left\vert
\eta\left(  \sigma+iT\right)  \right\vert ^{2}$}

For large $T$ and fixed $\sigma$ with $\left\vert \Gamma\left(  \sigma
+iT\right)  \right\vert ^{2}=2\pi T^{2\sigma-1}e^{-\pi T}\left(  1+O\left(
\frac{1}{T}\right)  \right)  $, the functional equation of $\left\vert
\eta\left(  \sigma+iT\right)  \right\vert ^{2}$ in (\ref{func_eq_abs_eta^2})
becomes
\begin{equation}
\left\vert \eta\left(  1-\sigma+iT\right)  \right\vert ^{2}=\left(
2\pi\right)  ^{1-2\sigma}C\left(  \sigma\right)  T^{2\sigma-1}\left(
1+O\left(  \frac{1}{T}\right)  \right)  \;\left\vert \eta\left(
\sigma+iT\right)  \right\vert ^{2}\label{func_eq_abs_eta^2_largeT}%
\end{equation}

\section{Order computation of $\Phi_{\sigma}\left(  T\right)  $}

\label{sec_computation_order_PHI}We concentrate on the series%
\begin{equation}
S_{\sigma}\left(  T\right)  =\sum_{k=0}^{\infty}\frac{\int_{0}^{\frac{\pi
T^{2}}{8\left\vert 2k+1\right\vert }}x^{\sigma-iT-1}\tan\left(  x\right)
dx}{\left(  2k+1\right)  ^{1-\sigma-iT}}\label{def_series_in_PHI}%
\end{equation}
in (\ref{def_PHI_series}). Invoking the complex integral (\ref{TanInt_complex}%
) in Appendix \ref{sec_TanInt}
\[
\int_{0}^{x}u^{s}\tan\left(  u\right)  du=\frac{-ix^{s+1}}{1+e^{i\pi\left(
s+1\right)  }}\int_{0}^{\pi}e^{i\theta\left(  s+1\right)  }\tan\left(
xe^{i\theta}\right)  d\theta
\]
valid for real $x$, different from poles of $\tan\left(  x\right)  $, into the
series (\ref{def_series_in_PHI}) gives%
\[
S_{\sigma}\left(  T\right)  =\frac{-i\left(  \frac{\pi T^{2}}{8}\right)
^{\sigma-iT}}{1+e^{i\pi\left(  \sigma-iT\right)  }}\sum_{k=0}^{\infty}\frac
{1}{\left(  2k+1\right)  ^{1-2iT}}\int_{0}^{\pi}e^{i\theta\left(
\sigma-iT\right)  }\tan\left(  \frac{\pi T^{2}}{8\left\vert 2k+1\right\vert
}e^{i\theta}\right)  d\theta
\]
With%
\begin{align*}
\tan\left(  \frac{\pi T^{2}}{8\left\vert 2k+1\right\vert }e^{i\theta}\right)
&  =-i\frac{e^{i\frac{\pi T^{2}}{8\left\vert 2k+1\right\vert }e^{i\theta}%
}-e^{-i\frac{\pi T^{2}}{8\left\vert 2k+1\right\vert }e^{i\theta}}}%
{e^{i\frac{\pi T^{2}}{8\left\vert 2k+1\right\vert }e^{i\theta}}+e^{-i\frac{\pi
T^{2}}{8\left\vert 2k+1\right\vert }e^{i\theta}}}=-i\frac{1-e^{2i\frac{\pi
T^{2}}{8\left\vert 2k+1\right\vert }e^{i\theta}}}{1+e^{2i\frac{\pi T^{2}%
}{8\left\vert 2k+1\right\vert }e^{i\theta}}}\\
&  =-i\frac{1-e^{2i\frac{\pi T^{2}}{8\left\vert 2k+1\right\vert }\cos\theta
}e^{-2\frac{\pi T^{2}}{8\left\vert 2k+1\right\vert }\sin\theta}}%
{1+e^{2i\frac{\pi T^{2}}{8\left\vert 2k+1\right\vert }\cos\theta}%
e^{-2\frac{\pi T^{2}}{8\left\vert 2k+1\right\vert }\sin\theta}}%
\end{align*}
we find%
\[
S_{\sigma}\left(  T\right)  =-\frac{\left(  \frac{\pi}{8}\right)  ^{\sigma
-iT}T^{2\sigma-2iT}}{e^{-\pi T}+e^{i\pi\sigma}}\sum_{k=0}^{\infty}%
\frac{e^{-\pi T}}{\left(  2k+1\right)  ^{1-2iT}}\Upsilon_{\sigma}\left(
T\right)
\]
where
\[
\Upsilon_{\sigma}\left(  T\right)  =\int_{0}^{\pi}e^{T\theta}\frac
{e^{-i\sigma\theta}\left(  1-e^{i\frac{\pi T^{2}}{4\left\vert 2k+1\right\vert
}\cos\theta}e^{-\frac{\pi T^{2}}{4\left\vert 2k+1\right\vert }\sin\theta
}\right)  }{1+e^{i\frac{\pi T^{2}}{4\left\vert 2k+1\right\vert }\cos\theta
}e^{-\frac{\pi T^{2}}{4\left\vert 2k+1\right\vert }\sin\theta}}d\theta
=\int_{0}^{\pi}e^{T\theta}b\left(  \theta\right)  d\theta
\]

We investigate the integrand%
\[
b\left(  \theta\right)  =\frac{e^{-i\sigma\theta}-e^{-i\sigma\theta}%
e^{i\frac{\pi T^{2}}{4\left\vert 2k+1\right\vert }\cos\theta}e^{-\frac{\pi
T^{2}}{4\left\vert 2k+1\right\vert }\sin\theta}}{1+e^{i\frac{\pi T^{2}%
}{4\left\vert 2k+1\right\vert }\cos\theta}e^{-\frac{\pi T^{2}}{4\left\vert
2k+1\right\vert }\sin\theta}}%
\]
Splitting the integrand into a real and an imaginary part $b\left(
\theta\right)  =b_{R}\left(  \theta\right)  +ib_{I}\left(  \theta\right)  $
yields%
\[
\Upsilon_{\sigma}\left(  T\right)  =\int_{0}^{\pi}e^{T\theta}b_{R}\left(
\theta\right)  d\theta+i\int_{0}^{\pi}e^{T\theta}b_{I}\left(  \theta\right)
d\theta
\]
where%
\[
b_{R}\left(  \theta\right)  =\frac{\cos\left(  \sigma\theta\right)  \left(
1-e^{-\frac{\pi T^{2}}{2\left\vert 2k+1\right\vert }\sin\theta}\right)
-2\sin\left(  \sigma\theta\right)  \sin\left(  \frac{\pi T^{2}}{4\left\vert
2k+1\right\vert }\cos\theta\right)  e^{-\frac{\pi T^{2}}{4\left\vert
2k+1\right\vert }\sin\theta}}{1+2e^{-\frac{\pi T^{2}}{4\left\vert
2k+1\right\vert }\sin\theta}\cos\left(  \frac{\pi T^{2}}{4\left\vert
2k+1\right\vert }\cos\theta\right)  +e^{-\frac{\pi T^{2}}{2\left\vert
2k+1\right\vert }\sin\theta}}%
\]
and%
\[
b_{I}\left(  \theta\right)  =-\frac{\sin\left(  \sigma\theta\right)  \left(
1-e^{-\frac{\pi T^{2}}{2\left\vert 2k+1\right\vert }\sin\theta}\right)
-2\cos\left(  \sigma\theta\right)  \sin\left(  \frac{\pi T^{2}}{4\left\vert
2k+1\right\vert }\cos\theta\right)  e^{-\frac{\pi T^{2}}{4\left\vert
2k+1\right\vert }\sin\theta}}{1+2e^{-\frac{\pi T^{2}}{4\left\vert
2k+1\right\vert }\sin\theta}\cos\left(  \frac{\pi T^{2}}{4\left\vert
2k+1\right\vert }\cos\theta\right)  +e^{-\frac{\pi T^{2}}{2\left\vert
2k+1\right\vert }\sin\theta}}%
\]
We can apply the Integral Mean Value theorem to each real integral and find
for a value $\phi_{R}\in\left[  0,\pi\right]  $ and $\phi_{I}\in\left[
0,\pi\right]  $, both depending on both $\sigma$ and $\theta$,%
\[
\Upsilon_{\sigma}\left(  T\right)  =\frac{e^{T\pi}-1}{T}\left(  b_{R}\left(
\phi_{R}\right)  +ib_{I}\left(  \phi_{I}\right)  \right)
\]
Hence, for large $T$, it holds that%
\begin{equation}
S_{\sigma}\left(  T\right)  =-\left(  \frac{\pi}{8}\right)  ^{\sigma
-iT}T^{2\sigma-1-2iT}\sum_{k=0}^{\infty}\frac{e^{-i\pi\sigma}\left(
b_{R}\left(  \phi_{R}\right)  +ib_{I}\left(  \phi_{I}\right)  \right)
}{\left(  2k+1\right)  ^{1-2iT}}+O\left(  e^{-\pi T}\right)
\label{def_series_in_PHI_large_T}%
\end{equation}
There are two separate cases: (i) $\sin\theta>0$ and (ii) $\sin\theta=0$.

(i) If $\sin\theta>0$, then both $b_{R}\left(  \theta\right)  =\cos\left(
\sigma\theta\right)  +O\left(  e^{-\frac{\pi T^{2}}{2\left\vert
2k+1\right\vert }\sin\theta}\right)  $ and $b_{I}\left(  \theta\right)
=\sin\left(  \sigma\theta\right)  +O\left(  e^{-\frac{\pi T^{2}}{2\left\vert
2k+1\right\vert }\sin\theta}\right)  $ are of the same order in $T$ and
$b_{R}\left(  \phi_{R}\right)  +ib_{I}\left(  \phi_{I}\right)  =c+O\left(
T^{-b}\right)  $, where $b>0$ and $c$ are constants, so that
(\ref{def_series_in_PHI_large_T}) leads to $S_{\sigma}\left(  T\right)
=O\left(  T^{2\sigma-1+\varepsilon}\right)  $.

(ii) If $\sin\theta=0$, then the denominator in $b_{R}\left(  \theta\right)  $
and $b_{I}\left(  \theta\right)  $ equals $\left(  2\cos\left(  \frac{\pi
T^{2}}{8\left\vert 2k+1\right\vert }\right)  \right)  ^{2}$. Further, only
$\theta=\pi$ is possible (else for $\theta=0$, $b_{R}\left(  \theta\right)
=0$ which is incorrect) leading to
\[
\left\{
\begin{array}
[c]{c}%
b_{R}\left(  \pi\right)  =-\sin\left(  \sigma\pi\right)  \tan\left(  \frac{\pi
T^{2}}{8\left(  2k+1\right)  }\right)  \\
b_{I}\left(  \pi\right)  =-\cos\left(  \sigma\pi\right)  \tan\left(  \frac{\pi
T^{2}}{8\left(  2k+1\right)  }\right)
\end{array}
\right.
\]
where we must exclude poles of $\tan\left(  \frac{\pi T^{2}}{8\left(
2k+1\right)  }\right)  $. If both $\phi_{R}=\phi_{I}=\pi$, then
(\ref{def_series_in_PHI_large_T}) becomes%
\begin{equation}
S_{\sigma}\left(  T\right)  =-e^{-2i\pi\sigma}\left(  \frac{\pi}{8}\right)
^{\sigma-iT}T^{2\sigma-1-2iT}\sum_{k=0}^{\infty}\frac{\tan\left(  \frac{\pi
T^{2}}{8\left(  2k+1\right)  }\right)  }{\left(  2k+1\right)  ^{1-2iT}%
}+O\left(  e^{-\pi T}\right)  \label{def_series_in_PHI_large_T_sin(theta)=0}%
\end{equation}
It follows from (\ref{I_T(t)_integral_absEtaGamma_residue_sums_Zeta(1-2iT)}),
with
\[
\sum_{k=0}^{\infty}\frac{\sin\left(  2T\log\left(  \frac{\pi}{t}\left\vert
2k+1\right\vert \right)  \right)  \tan\left(  \frac{t^{2}}{2\pi\left\vert
2k+1\right\vert }\right)  }{2k+1}=\operatorname{Im}\left(  \sum_{k=0}^{\infty
}\frac{\left(  \frac{\pi}{t}\right)  ^{2iT}\tan\left(  \frac{t^{2}}%
{2\pi\left\vert 2k+1\right\vert }\right)  }{\left(  2k+1\right)  ^{1-2iT}%
}\right)
\]
that%
\[
\operatorname{Im}\left(  \left(  \frac{\pi}{t}\right)  ^{2iT}\sum
_{k=0}^{\infty}\frac{\tan\left(  \frac{t^{2}}{2\pi\left\vert 2k+1\right\vert
}\right)  }{\left(  2k+1\right)  ^{1-2iT}}\right)  =2\sinh\left(  T\pi\right)
H_{T}\left(  t\right)  +\tanh\left(  T\pi\right)  \operatorname{Re}\left[
\left(  \frac{\pi}{t}\right)  ^{2iT}\Lambda_{1}\left(  T\right)  \right]
\]
Thus, for $\frac{t^{2}}{2\pi}=\frac{\pi T^{2}}{8}$ or $t=\frac{\pi T}{2}$,
\[
\operatorname{Im}\left(  \left(  \frac{2}{T}\right)  ^{2iT}\sum_{k=0}^{\infty
}\frac{\tan\left(  \frac{\pi T^{2}}{8\left(  2k+1\right)  }\right)  }{\left(
2k+1\right)  ^{1-2iT}}\right)  =2\sinh\left(  T\pi\right)  H_{T}\left(
\frac{\pi T}{2}\right)  +\tanh\left(  T\pi\right)  \operatorname{Re}\left[
\left(  \frac{2}{T}\right)  ^{2iT}\Lambda_{1}\left(  T\right)  \right]
\]
For large $T$, we invoke $H_{T}\left(  \frac{\pi T}{2}\right)  =\frac{1}%
{2}\sqrt{\frac{2}{T}}e^{-\pi T}\left(  1+O\left(  \frac{1}{t}\right)  \right)
$ in (\ref{H_T(t)_very_large_t_asymptotic}), which leads to
\begin{align*}
\operatorname{Im}\left(  \left(  \frac{2}{T}\right)  ^{2iT}\sum_{k=0}^{\infty
}\frac{\tan\left(  \frac{\pi T^{2}}{8\left(  2k+1\right)  }\right)  }{\left(
2k+1\right)  ^{1-2iT}}\right)    & =\frac{1}{2}\sqrt{\frac{2}{T}}\left(
1+O\left(  \frac{1}{t}\right)  \right)  +\operatorname{Re}\left[  \left(
\frac{2}{T}\right)  ^{2iT}\Lambda_{1}\left(  T\right)  \right]  +O\left(
e^{-\pi T}\right)  \\
& =O\left(  T^{\varepsilon}\right)
\end{align*}
Hence, (\ref{def_series_in_PHI_large_T_sin(theta)=0}) is $S_{\sigma}\left(
T\right)  =-e^{-2i\pi\sigma}\left(  \frac{\pi}{8}\right)  ^{\sigma
-iT}T^{2\sigma-1-2iT}O\left(  T^{\varepsilon}\right)  $, which leads again to
$S_{\sigma}\left(  T\right)  =O\left(  T^{2\sigma-1+\varepsilon}\right)  $.
The other possible cases $\phi_{R}=\pi$ and $\sin\phi_{I}>0$ or $\phi_{I}=\pi$
and $\sin\phi_{R}>0$ are a combination of both above, also leading to
$S_{\sigma}\left(  T\right)  =O\left(  T^{2\sigma-1+\varepsilon}\right)  $.

\textbf{In summary}, we conclude that the \emph{highest} possible order of
$\Phi_{\sigma}\left(  T\right)  =O\left(  T^{2\sigma-1+\varepsilon}\right)  $
for $\sigma>0$. The simple, but rough estimate (\ref{TanInt_complex_large_x})
leads in (\ref{def_series_in_PHI}) faster to $\Phi_{\sigma}\left(  T\right)
=O\left(  T^{2\sigma-1+\varepsilon}\right)  $.

\section{The integral $T_{s}\left(  x\right)  =\int_{0}^{x}u^{s}\tan\left(
u\right)  du$}

\label{sec_TanInt}The integral $T_{s}\left(  x\right)  =\int_{0}^{x}u^{s}%
\tan\left(  u\right)  du$, with real $x\geq0$ and complex $s$, that appears in
$\Phi_{\sigma}\left(  T;\xi\right)  $ in (\ref{def_PHI_series}) and avoids
integration through the poles of $\tan\left(  x\right)  $, is not known in
analytic form. Since $\tan\left(  x\right)  =x+O\left(  x^{3}\right)  $, the
integral $\int_{0}^{\varepsilon}x^{s+1}dx=\frac{\varepsilon^{s+2}}{s+2}$
exists for $\operatorname{Re}\left(  s\right)  >-2$.

We briefly list different approaches here and dive a bit deeper in the complex
integral approach in Section \ref{sec_TanInt_complex}.

\subsection{Cauchy principal value}

\label{sec_Cauchy_PV_tanInt}The periodicity $\tan\left(  x+m\pi\right)
=\tan\left(  x\right)  $ suggests to split the integration interval as
$x=m\pi+r$, where $0\leq r<\pi$ and $m\in\mathbb{N}$. Then $T_{s}\left(
x\right)  $ becomes
\[
\int_{0}^{x}u^{s}\tan\left(  u\right)  du=\sum_{n=0}^{m-1}\int_{0}^{\pi
}\left(  n\pi+u\right)  ^{s}\tan\left(  u\right)  du+\int_{0}^{r}\left(
m\pi+u\right)  ^{s}\tan\left(  u\right)  du
\]
The tangens has a simple pole at $u=\frac{\pi}{2}$, which we need to exclude
by taking the Cauchy principal value (PV). Thus, we arrive for $x=m\pi+r$,
where $0\leq r<\pi$ and $m\in\mathbb{N}$, thus with $m=\left\lfloor \frac
{x}{\pi}\right\rfloor $ and $r=\left\langle \frac{x}{\pi}\right\rangle
\pi<\frac{\pi}{2}$, at%
\[
PV\int_{0}^{x}u^{s}\tan\left(  u\right)  du=\lim_{\varepsilon\rightarrow0}%
\sum_{n=0}^{m-1}\int_{0}^{\frac{\pi}{2}-\varepsilon}\left(  \left(
n\pi+u\right)  ^{s}-\left(  \left(  n+1\right)  \pi-u\right)  ^{s}\right)
\tan\left(  u\right)  du+\int_{0}^{r}\left(  m\pi+u\right)  ^{s}\tan\left(
u\right)  du
\]
In each integral, the Taylor series (\ref{Taylor_series_tan(x)}) of
$\tan\left(  u\right)  $, valid for $\left\vert u\right\vert <\frac{\pi}{2}$,
can be used.

\subsection{Complex integral $\int_{C}w^{s}\tan wdw$}

\label{sec_TanInt_complex}

\subsubsection{Circular contour}

A circular contour with radius $x$ centered at the origin over an angle
$0<\phi<\pi$ results in%
\[
\int_{C_{c}}w^{s}\tan wdw=\int_{0}^{x}u^{s}\tan\left(  u\right)  du+i\int
_{0}^{\phi}\left(  xe^{i\theta}\right)  ^{s}\tan\left(  xe^{i\theta}\right)
xe^{i\theta}d\theta+\int_{x}^{0}\left(  re^{i\phi}\right)  ^{s}\tan\left(
re^{i\phi}\right)  e^{i\phi}dr
\]
The contour $C_{c}$ encloses an analytic region (with semi-circles above the
poles of $\tan x$ on the real axis at $x=\frac{\pi}{2}\left(  1+2k\right)  $)
and we obtain%
\[
\int_{0}^{x}u^{s}\tan\left(  u\right)  du=-ix^{s+1}\int_{0}^{\phi}%
e^{i\theta\left(  s+1\right)  }\tan\left(  xe^{i\theta}\right)  d\theta
+e^{i\phi\left(  s+1\right)  }\int_{0}^{x}r^{s}\tan\left(  re^{i\phi}\right)
dr
\]
If $\phi\rightarrow\pi$, then the line $re^{i\phi}$ approaches $-r$, but still
lies above the negative real axis $r$ (and thus above the branch-cut),
yielding%
\[
\int_{0}^{x}u^{s}\tan\left(  u\right)  du-e^{i\pi\left(  s+1\right)  }\int
_{0}^{x}u^{s}\tan\left(  -u\right)  du=-ix^{s+1}\int_{0}^{\pi}e^{i\theta
\left(  s+1\right)  }\tan\left(  xe^{i\theta}\right)  d\theta
\]
Since $\tan\left(  -u\right)  =-\tan\left(  u\right)  $, we have%
\[
\left(  1+e^{i\pi\left(  s+1\right)  }\right)  \int_{0}^{x}u^{s}\tan\left(
u\right)  du=-ix^{s+1}\int_{0}^{\pi}e^{i\theta\left(  s+1\right)  }\tan\left(
xe^{i\theta}\right)  d\theta
\]
Because $1+e^{i\pi\left(  s+1\right)  }=1-e^{i\pi s}=0$ if $s=2m$, where
$m\in\mathbb{N}$, the right-hand side vanishes for real and even $s$.

\textbf{In summary}, we arrive for $\operatorname{Re}\left(  s\right)  >-2$,
except for real, even $s=2m$, at,
\begin{equation}
\int_{0}^{x}u^{s}\tan\left(  u\right)  du=\frac{-ix^{s+1}}{1+e^{i\pi\left(
s+1\right)  }}\int_{0}^{\pi}e^{i\theta\left(  s+1\right)  }\tan\left(
xe^{i\theta}\right)  d\theta\label{TanInt_complex}%
\end{equation}
Again, we must exclude the real values of $x=\frac{\pi}{2}\left(  1+2k\right)
$ at which $\tan x$ has a pole.

\subsubsection{The complex integral (\ref{TanInt_complex})}

\paragraph{Large $x$ asymptotic}

In (\ref{TanInt_complex}),
\[
\tan\left(  xe^{i\theta}\right)  =\frac{1}{i}\frac{e^{ixe^{i\theta}%
}-e^{-ixe^{i\theta}}}{e^{ixe^{i\theta}}+e^{-ixe^{i\theta}}}=\frac{1}{i}%
\frac{e^{2ixe^{i\theta}}-1}{e^{2ixe^{i\theta}}+1}=-\frac{1}{i}\frac
{1-e^{2ix\cos\theta-2x\sin\theta}}{1+e^{2ix\cos\theta-2x\sin\theta}}%
\]
shows, for large $x$, that $\tan\left(  xe^{i\theta}\right)  \rightarrow
-\frac{1}{i}$ for $0<\theta<\pi$, where $\sin\theta>0$. Hence, for large $x$
and ignoring $\theta=0$ and $\theta=\pi$ or $\varepsilon\downarrow0$, in
\[
\int_{0}^{x}u^{s}\tan\left(  u\right)  du=\frac{-ix^{s+1}}{1-e^{i\pi s}}%
\lim_{\varepsilon\rightarrow0}\int_{\varepsilon}^{\pi-\varepsilon}%
e^{i\theta\left(  s+1\right)  }\tan\left(  xe^{i\theta}\right)  d\theta
\]
we approximately find%
\begin{align*}
\int_{0}^{x}u^{s}\tan\left(  u\right)  du &  \sim\frac{x^{s+1}}{1-e^{i\pi s}%
}\lim_{\varepsilon\rightarrow0}\int_{\varepsilon}^{\pi-\varepsilon}%
e^{i\theta\left(  s+1\right)  }d\theta=\frac{x^{s+1}}{1-e^{i\pi s}}%
\lim_{\varepsilon\rightarrow0}\frac{e^{i\left(  \pi-\varepsilon\right)
\left(  s+1\right)  }-e^{i\varepsilon\left(  s+1\right)  }}{i\left(
s+1\right)  }\\
&  =-\frac{x^{s+1}}{i\left(  s+1\right)  }\frac{1+e^{i\pi s}}{1-e^{i\pi s}}%
\end{align*}
\textbf{In summary}, for large $x$ (excluding the poles of tan$\left(
x\right)  $), we arrive at%
\begin{equation}
\int_{0}^{x}u^{s}\tan\left(  u\right)  du\sim-\frac{x^{s+1}}{s+1}\cot\left(
\frac{\pi}{2}s\right)  \label{TanInt_complex_large_x}%
\end{equation}

\paragraph{Series expansion}

Partial integration of the integral (\ref{TanInt_complex}) provides the
representation%
\begin{equation}
\int_{0}^{x}u^{s}\tan\left(  u\right)  du=-x^{s}\log\cos\left(  x\right)
-\frac{isx^{s}}{1-e^{i\pi s}}\int_{0}^{\pi}e^{i\theta s}\log\cos\left(
xe^{i\theta}\right)  d\theta\label{TanInt_complex_2_logcos(z)}%
\end{equation}
After series expansion,\textbf{ }(\ref{TanInt_complex_2_logcos(z)}) equals%

\begin{equation}
\int_{0}^{x}u^{s}\tan\left(  u\right)  du=-x^{s}\log\left(  2\cos\left(
x\right)  \right)  +\frac{isx^{s+1}}{s+1}\frac{e^{i\pi s}+1}{e^{i\pi s}%
-1}-\frac{isx^{s}}{1-e^{i\pi s}}\sum_{k=1}^{\infty}\frac{\left(  -1\right)
^{k-1}}{k}\int_{0}^{\pi}e^{i\theta s}e^{2ikxe^{i\theta}}d\theta
\label{TanInt_complex_series}%
\end{equation}
Introducing the Taylor series of the exponential, the integral
\begin{align*}
\int_{0}^{\pi}e^{i\theta s}e^{2ikxe^{i\theta}}d\theta & =i\sum_{m=0}^{\infty
}\frac{\left(  -1\right)  ^{m}\left(  -2ikz\right)  ^{m}}{m!\left(
m+s\right)  }-ie^{i\pi s}\sum_{m=0}^{\infty}\frac{\left(  -1\right)
^{m}\left(  2ikz\right)  ^{m}}{m!\left(  m+s\right)  }\\
& =i\Gamma\left(  s\right)  \left(  \gamma^{\ast}\left(  s,-2kxi\right)
-e^{i\pi s}\gamma^{\ast}\left(  s,2kxi\right)  \right)
\end{align*}
can be written in terms of entire incomplete Gamma function $\gamma^{\ast
}\left(  a,z\right)  =\frac{1}{\Gamma\left(  a\right)  }\sum_{k=0}^{\infty
}\frac{\left(  -1\right)  ^{k}z^{k}}{k!\left(  a+k\right)  }$ (see e.g.
\cite[Chapter 16]{PVM_Mittag-Leffler_Gamma}), leading to%
\begin{equation}
\int_{0}^{x}u^{s}\tan\left(  u\right)  du=-x^{s}\log\left(  2\cos\left(
x\right)  \right)  +\frac{isx^{s+1}}{s+1}\frac{e^{i\pi s}+1}{e^{i\pi s}%
-1}+\frac{sx^{s}\Gamma\left(  s\right)  }{1-e^{i\pi s}}\sum_{k=1}^{\infty
}\frac{\left(  -1\right)  ^{k-1}}{k}\left(  \gamma^{\ast}\left(
s,-2ikx\right)  -e^{i\pi s}\gamma^{\ast}\left(  s,2ikx\right)  \right)
\label{TanInt_complex_2_logcos(z)_entire_incomplete_Gamma}%
\end{equation}

\paragraph{Asymptotic expansion of (\ref{TanInt_complex_series})}

The series in (\ref{TanInt_complex_series}) is absolutely convergent for
$x>0$. Indeed, for $s=\sigma\pm iT$, it holds that $\left\vert \int_{0}^{\pi
}e^{i\theta s}e^{2ikze^{i\theta}}d\theta\right\vert \leq\int_{0}^{\pi}e^{\mp
T\theta}e^{-2kz\sin\theta}d\theta$ and
\[
\left\vert \sum_{k=1}^{\infty}\frac{\left(  -1\right)  ^{k-1}}{k}\int_{0}%
^{\pi}e^{i\theta s}e^{2ikxe^{i\theta}}d\theta\right\vert \leq\sum
_{k=1}^{\infty}\frac{1}{k}\left\vert \int_{0}^{\pi}e^{i\theta s}%
e^{2ikxe^{i\theta}}d\theta\right\vert \leq\sum_{k=1}^{\infty}\frac{1}{k}%
\int_{0}^{\pi}e^{\mp T\theta}e^{-2kx\sin\theta}d\theta
\]
Confining to $s=\sigma-iT$, which is here relevant for $\Phi_{\sigma}\left(
T\right)  $ in (\ref{def_PHI_series}), we have $\int_{0}^{\pi}e^{T\theta
}e^{-2kx\sin\theta}d\theta<e^{T\pi}\int_{0}^{\pi}e^{-2kx\sin\theta}d\theta$.
The integral $\int_{0}^{\pi}e^{-w\sin\theta}d\theta=2\int_{0}^{1}%
\frac{e^{-wzu}}{\sqrt{1-u^{2}}}du=\pi$ $\left(  I_{0}\left(  w\right)
-L_{0}\left(  w\right)  \right)  $ can be written in terms of the modified
Bessel $I_{v}\left(  z\right)  $ function and Struve $L_{v}\left(  z\right)  $
function \cite[Chapter 11]{Olver}. Moreover, $\int_{0}^{\pi}e^{-\left\vert
w\right\vert \sin\theta}d\theta\sim\frac{2}{\left\vert w\right\vert }$ rapidly
for large $\left\vert w\right\vert >1$ and $\int_{0}^{\pi}e^{-\left\vert
w\right\vert \sin\theta}d\theta=\int_{0}^{\pi}(1-\left\vert w\right\vert
\sin\theta)d\theta=\pi-2\left\vert w\right\vert $ for small $w$. Hence, for
large $x$, we find%
\[
\left\vert \sum_{k=1}^{\infty}\frac{\left(  -1\right)  ^{k-1}}{k}\int_{0}%
^{\pi}e^{i\theta s}e^{2ikxe^{i\theta}}d\theta\right\vert <e^{T\pi}\frac{2}%
{x}\sum_{k=1}^{\infty}\frac{1}{k^{2}}=e^{T\pi}\frac{2}{x}\frac{\pi^{2}}{6}%
\]
which illustrates that $\frac{isx^{s}}{1-e^{i\pi s}}\sum_{k=1}^{\infty}%
\frac{\left(  -1\right)  ^{k-1}}{k}\int_{0}^{\pi}e^{i\theta s}%
e^{2ikxe^{i\theta}}d\theta=O\left(  sx^{s-1}\right)  $. Hence, for large $x$
and large $T$ in $s=\sigma-iT$, we arrive at%
\begin{equation}
\int_{0}^{x}u^{s}\tan\left(  u\right)  du=-x^{s}\log\left(  2\cos\left(
x\right)  \right)  +\frac{isx^{s+1}}{s+1}\frac{e^{i\pi s}+1}{e^{i\pi s}%
-1}+O\left(  sx^{s-1}\right)
\label{TanInt_asymptotic_large_x_orderO(x^(s-2)_logcos}%
\end{equation}

After using $\log\cos\left(  x\right)  =ix+\log\left(  1+e^{-2ix}\right)
-\log2$, (\ref{TanInt_asymptotic_large_x_orderO(x^(s-2)_logcos}) becomes%
\[
\int_{0}^{x}u^{s}\tan\left(  u\right)  du=ix^{s+1}\left(  \frac{2s+1-e^{i\pi
s}}{\left(  s+1\right)  \left(  1-e^{i\pi s}\right)  }\right)  -x^{s}%
\log\left(  1+e^{-2ix}\right)  +O\left(  sx^{s-1}\right)
\]
For $s=\sigma-iT$ and large $T$, for which $e^{i\pi s}=e^{i\pi\sigma}e^{\pi
T}$, the first, highest order term rapidly tends to $i\frac{x^{s+1}}{s+1}$,
which agrees with the rough estimate (\ref{TanInt_complex_large_x}).

\textbf{In summary}, for large $x$ (not equal to poles of $\tan\left(
x\right)  $) and large $T$ in $s=\sigma-iT$, we obtain the asymptotic%
\begin{equation}
\int_{0}^{x}u^{s}\tan\left(  u\right)  du=i\frac{x^{s+1}}{s+1}-x^{s}%
\log\left(  1+e^{-2ix}\right)  +O\left(  sx^{s-1}\right)
\label{TanInt_asymptotic_large_x_orderO(x^(s-2)}%
\end{equation}

\end{document}